\documentclass{amsart}
\usepackage{amsmath,amsthm,amssymb,IMjournal}

\usepackage{tikz}
\usetikzlibrary{positioning, calc, arrows.meta}

\usepackage{graphicx}       
\usepackage{multicol}        % used for the two-column index
\usepackage[bottom]{footmisc}% places footnotes at page bottom
\usepackage{appendix}
\usepackage{graphicx}
\usepackage{subcaption}
\usepackage{newtxtext}
\usepackage[varvw]{newtxmath}     
\usepackage{graphicx}
\usepackage{bm}
\usepackage{transparent}
\usepackage{booktabs}
\usepackage[table]{xcolor} 
\usepackage{mathtools}
\usepackage{algorithm}
\usepackage{algorithmic}

\usepackage{multirow}

\usepackage[dvipsnames]{xcolor}
\usepackage{lipsum}
\usepackage{amsfonts}
\usepackage{graphicx}
\usepackage{epstopdf}
\usepackage{algorithmic}
\ifpdf
  \DeclareGraphicsExtensions{.eps,.pdf,.png,.jpg}
\else
  \DeclareGraphicsExtensions{.eps}
\fi

\newcommand{\PA}[1]{\textcolor{black}{#1}}

\begin{document}

%\numberwithin{equation}{section}

\title{\PA{Deflated Krylov subspace solvers for the pseudo-stress unsteady Stokes problem: a numerical comparison}}

\author{\|Alessandra |Cancrini*|\ORC{0009-0005-6967-290X}, 
        \|Gabriele |Ciaramella*|, \|Luca |Formaggia*|, \|Paola~F. |Antonietti*|}
\thanks
This work is funded by the European Union (ERC SyG, NEMESIS, project number 101115663). Views and opinions expressed are, however, those of the authors only and do not necessarily reflect those of the European Union or the European Research Council Executive Agency. All authors are members of the Indam GNCS group.
\\
*MOX, Dipartimento di Matematica, Politecnico di Milano, Piazza Leonardo da Vinci 32, Milan, 20133, Italy. \\ E-mail:
\texttt{alessandra.cancrini@polimi.it}, \\
\texttt{gabriele.ciaramella@polimi.it}, \\
\texttt{luca.formaggia@polimi.it}, \\
\texttt{paola.antonietti@polimi.it}
\endthanks
%\rec {December 11, 2025}

%\dedicatory{Cordially dedicated to ...}
%\enddedicatory

\abstract 
%We consider the solution of the unsteady Stokes problem in its pseudo-stress formulation by means of deflated Krylov subspace methods. 
\PA{We consider deflated Krylov subspace iterative methods for solving the algebraic system stemming from the unsteady Stokes problem in its pseudo-stress formulation discretised in space via a polytopal discontinuous Galerkin method and in time with implicit integration schemes}. The deflation strategy involves an inner system corresponding to a \PA{discrete} Laplace problem, whose solution can be computed either exactly (\PA{\emph{exact deflation}}) or approximately (\PA{\emph{inexact deflation}}), \PA{leading 
%These two settings 
%give rise to different formulations of the deflated problem and 
to different iterative solution strategies}. For \PA{\emph{exact deflation}}, we investigate \PA{Conjugate Gradient} (CG) and \PA{Generalized Minimal Residual (GMRES) iterative solvers} as outer solvers. For \PA{\emph{inexact deflation}}, we propose two approaches: an inexact deflated \PA{approach} and a variable preconditioner strategy, combined with flexible CG and GMRES. %\PA{ respectively}.
%, namely \mbox{FCG-KR}, FCG-N and FGMRES. 
We provide an overview of the theoretical foundations and algorithmic aspects of the \PA{proposed} methods, complemented by numerical experiments assessing their convergence and performance across different spatial and temporal resolutions and inner solver tolerances.
   %We study ... 7 to 12 lines optimum; references in the abstract should be given in full form, e.g. V. Nov\'ak, M. Novotn\'y (2000).
\endabstract



\section{Introduction}
\PA{
 In this paper we consider the time-dependent Stokes problem in its pseudo-stress formulation, motivated by} the importance of an accurate approximation of the stress, e.g., in non-Newtonian
models and in coupled problems
such as fluid-structure interaction. Since reconstructing the stress a
posteriori from the velocity may compromise accuracy, it is natural to
approximate it directly as an unknown; however, the
stress-velocity-pressure formulation requires enforcing the symmetry of the
stress tensor at the discrete level. This
difficulty is avoided by the pseudo-stress, a nonsymmetric
tensor (see, e.g.,~\cite{Cancrini, CaiLee2004, Cai2007}).
 %the importance of unsteady incompressible flow models and the need for accurate numerical approximations of both velocity and stress-related quantities. By incorporating the pressure and velocity gradient into a single tensor variable, the pseudo-stress formulation provides a natural setting for mixed numerical methods and enables direct approximation of quantities relevant to \PA{viscous flow analysis}; see, e.g.,~\cite{CaiLee2004, Cai2007, Cancrini}.} 
 We consider a deflation-based solution strategy~\cite{Kahl} \PA{for the efficient solution of the resulting algebraic system}. As shown in~\cite{Cancrini_deflated}, this strategy involves solving an inner \PA{algebraic} system that reduces to a Laplacian problem. The accuracy with which this system is solved has important consequences for the properties of the resulting deflated problem~\cite{Kahl, Nabben2006} and, in turn, for the choice of the outer iterative method. In particular, we distinguish between {\PA{\emph{exact deflation}}}, where the inner system is solved by a direct solver, and \PA{\emph{inexact deflation}}, where an approximate solution is obtained, for instance, by multigrid methods such as the one proposed in~\cite{Cancrini_deflated}. 
 
\begin{figure}[t]
\centering
\resizebox{0.99\textwidth}{!}{%
\begin{tikzpicture}[
    node distance=0.45cm and 0.7cm,
    block/.style={
        draw,
        rounded corners,
        align=center,
        text width=3.3cm,
        minimum height=0.65cm,
        inner sep=3pt,
        font=\footnotesize
    },
    exactblock/.style={
    block,
    fill=blue!10,
    draw=blue!60!black
},
inexactblock/.style={
    block,
    fill=orange!12,
    draw=orange!70!black
},
mainblock/.style={
    block,
    fill=gray!12,
    draw=black!95
},
    arrow/.style={-{Stealth}, semithick}
]

\node[mainblock, text width=5cm] (main) {
    \textbf{Unsteady Stokes problem}\\ in its pseudo-stress formulation
};

\node[mainblock, text width=5cm, below=of main] (deflated) {
    \textbf{Deflation strategy}\\
    requires solving an inner Laplace problem
};

\draw[arrow] (main) -- (deflated);

\node[exactblock,  text width=5cm, below left=of deflated] (exact) {
    \textbf{Inner problem solved exactly}\\
    by a direct solver
};

\node[inexactblock, text width=6cm, below right=of deflated] (inexact) {
    \textbf{Inner problem solved inexactly}\\
    by a multigrid method\\
    (with fixed or adaptive inner tolerance)
};

\draw[arrow] (deflated) -- (exact);
\draw[arrow] (deflated) -- (inexact);

\coordinate (exactstart) at (exact.south);

\node[exactblock, text width=3cm, anchor=north]
    (exactmethods) at ([yshift=-0.45cm]exactstart) {
    \textbf{Outer solver}\\
    CG or GMRES
};

\draw[arrow] (exactstart) -- (exactmethods.north);

% Two vertical branches from Exact deflation
%\coordinate (cgstart) at ([xshift=-1cm]exact.south);
%\coordinate (gmresstart) at ([xshift=1cm]exact.south);

%\node[exactblock, text width=1.5cm, anchor=north]
%    (exactmethodsCG) at ([yshift=-0.45cm]cgstart) {CG};

%\node[exactblock, text width=1.5cm, anchor=north]
%    (exactmethodsGMRES) at ([yshift=-0.45cm]gmresstart) {GMRES};

% Two vertical branches from \PA{\emph{inexact deflation}}
\coordinate (operatorstart) at ([xshift=-1.5cm]inexact.south);
\coordinate (precstart) at ([xshift=1.5cm]inexact.south);

\node[inexactblock, text width=2.2cm, anchor=north]
    (operator) at ([yshift=-0.45cm]operatorstart) {
    \textbf{Inexact operator}\\
    Outer solver: \mbox{FCG-KR}
};

\node[inexactblock, text width=3cm, anchor=north]
    (prec) at ([yshift=-0.45cm]precstart) {
    \textbf{Variable preconditioner}\\
    Outer solver: \\ \mbox{FCG-N} or FGMRES
};

%\draw[arrow] (cgstart) -- (exactmethodsCG.north);
%\draw[arrow] (gmresstart) -- (exactmethodsGMRES.north);

\draw[arrow] (operatorstart) -- (operator.north);
\draw[arrow] (precstart) -- (prec.north);

\end{tikzpicture}%
}
\footnotesize
\caption{Overview of the deflation strategies and Krylov methods
investigated in this work.}
\label{fig:organization}
\end{figure}
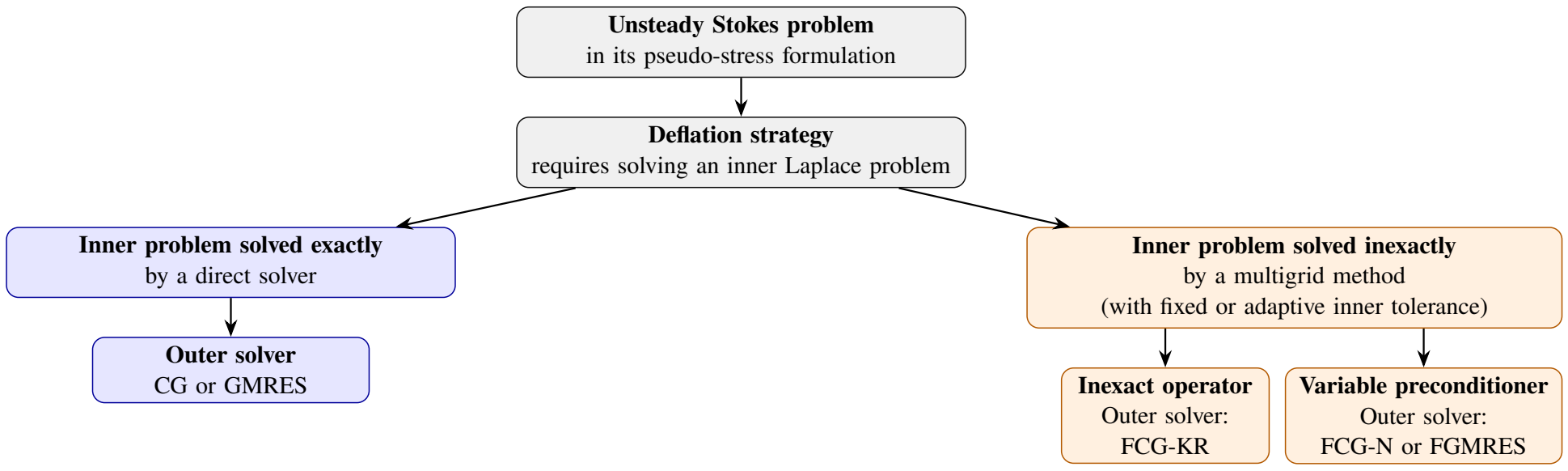

 \textcolor{black}{This work was triggered by a question raised by the third author, L.F., during an internal seminar at MOX, while the first author, A.C., was presenting the results of~\cite{CancriniCiaramella, Cancrini_deflated}, where
a flexible CG method was used as an outer solver: \emph{is GMRES a valid
alternative in this setting?} To answer, we investigate}
 \PA{ %These two settings motivate investigating 
 different Krylov subspace methods, as outlined in Figure~\ref{fig:organization}.} We first \PA{analyse} the exact setting, considering CG and GMRES~\cite{Ciaramella} as outer solvers and discussing their theoretical properties and numerical performance. We then address two formulations of \PA{\emph{inexact deflation}}, based on an inexact deflated operator and a variable preconditioner, respectively, and investigate their combination with flexible Krylov methods, namely \mbox{FCG-KR}~\cite{Kahl}, \mbox{FCG-N}~\cite{Notay} and FGMRES~\cite{Ciaramella, Saad1993}.\\
%%%%%%%%%%
%The theoretical findings are supported by numerical experiments.
%%%%%%%%%%

\PA{The remainder of the paper is organised as follows: in Section~\ref{sec:stokes_problem} we introduce the pseudo-stress unsteady Stokes problem and its fully discrete formulation. Section~\ref{sec:review_deflated} describes the deflation approach, while Section~\ref{sec:krylov} presents Krylov subspace methods for the deflated system.  
Section~\ref{sec:numerics} reports a broad set of numerical tests demonstrating the practical performance of the proposed approach.
Finally, Section~\ref{sec:conclusions} draws conclusions} and answers the initial question.
%%%%%%%%%%%
\section{Pseudo-stress unsteady Stokes problem \PA{and its fully discrete formulation}}\label{sec:stokes_problem}
We focus on the time-dependent Stokes problem \PA{modeling} incompressible viscous free flows, formulated in terms of a pseudo-stress unknown rather than its classical form, following the derivation presented in~\cite{Cancrini}. Let $\Omega\subset\mathbb{R}^d$, \textcolor{black}{$d = 2, 3$}, be a \textcolor{black}{bounded open} domain with Lipschitz boundary~$\partial\Omega$. The pseudo-stress variable is defined as $\boldsymbol{\sigma}(\boldsymbol{u},p) = \mu\boldsymbol{\nabla}\boldsymbol{u} - p\mathbb{I}_d$, where $\boldsymbol{u}$ is the flow velocity, $p$ its pressure and $\mathbb{I}_d$ the identity matrix in $\mathbb{R}^{d \times d}$. Let ${\rm \textbf{dev}}(\boldsymbol{\tau}) = \boldsymbol{\tau} - \frac1d {\rm tr}(\boldsymbol{\tau})\mathbb{I}_d$ be the deviatoric operator, where ${\rm tr}(\cdot)$ is the trace operator. %Then, the model problem can be rewritten as
%\begin{equation*}
%\begin{cases}
%  \frac1\mu \frac{\partial {\rm \textbf{dev}}(\boldsymbol{\sigma})}{\partial t} - \boldsymbol{\nabla}\left(\boldsymbol{\nabla}\cdot\boldsymbol{\sigma}\right)=\boldsymbol{F},  \qquad &\text{in }\Omega\times(0,T], \\ \boldsymbol{\nabla}\cdot\boldsymbol{\sigma}=\boldsymbol{g}_D, \;\; &{\rm on}\ \Gamma_D\times(0,T], \\ \boldsymbol{\sigma}\ \boldsymbol{n} = \boldsymbol{g}_N,\;\;  &{\rm on}\ \Gamma_N\times(0,T], \\ {\rm \textbf{dev}}(\boldsymbol{\sigma})(\cdot,t=0) = \boldsymbol{\sigma}_0, &\text{in }\Omega, 
%\end{cases}
%\label{eq:eqnn}
%\end{equation*}
%\\
%where $\mu>0$ is the fluid viscosity, and $T>0$ the final observation time. 
The boundary of $\Omega$ is partitioned as $ \Gamma_D\cup \Gamma_N = \partial\Omega$, with $\Gamma_D\cap \Gamma_N = \emptyset$. For simplicity, we assume both $\left|  \Gamma_D \right| > 0$ and $\left|   \Gamma_N \right| > 0$, with $|\cdot|$ denoting the Hausdorff measure.
%We also assume that $\boldsymbol{F}$ is sufficiently regular, $\boldsymbol{g}_N \in \boldsymbol{L}^2(\Gamma_N)$, $\boldsymbol{g}_D(t)\in \bm H^{\frac12}(\partial \Omega)$, and $\boldsymbol{\sigma}_0 \in \mathbb{L}^2(\Omega)$. 
To strongly enforce the essential traction condition on $\Gamma_N$, we define 
%the subspace 
$
\bm V = \mathbb{H}_{0,\Gamma_N}({\rm div}, \Omega) = \{\boldsymbol{\eta}\in\mathbb{H}({\rm div}, \Omega)\ | \ \langle\bm\eta\ \bm n,\bm v\rangle_{\partial\Omega}=0 \ \ \forall \bm v\in \bm H^1_{0,\Gamma_D}(\Omega)\},
$
where $\bm H^1_{0,\Gamma_D}(\Omega)= \{\boldsymbol{v} \in \bm H^1(\Omega)^d \;|\; \boldsymbol{v}=\boldsymbol{0} \; \text{on}\; \Gamma_D\}$.
Then, the corresponding weak formulation reads as follows: for any $t\in (0, T]$, find $\bm \sigma(t) \in \mathbb{H}_{0,\Gamma_N}({\rm div}, \Omega)$ such that  
\begin{equation}\label{weak_pb}
\mathcal{M}(\partial_t \bm \sigma, \bm \tau) + \mathcal{A} (\bm \sigma, \bm \tau) = F(\bm \tau) \quad \quad \quad \forall \, \boldsymbol{\tau}\in \mathbb{H}_{0,\Gamma_N}({\rm div}, \Omega), 
\end{equation}
where for any $\bm \sigma, \bm \tau \in \mathbb{H}_{0,\Gamma_N}({\rm div}, \Omega)$ we have defined
$
    \mathcal{M}(\bm \sigma, \bm \tau)  =  ( \mu^{-1} \boldsymbol{{\rm dev}}(\boldsymbol{\sigma}), \boldsymbol{{\rm dev}}(\boldsymbol{\tau}) )_{\Omega}, \\
    \mathcal{A}(\bm \sigma, \bm \tau) = (\boldsymbol{\nabla}\cdot\boldsymbol{\sigma}, \boldsymbol{\nabla}\cdot\boldsymbol{\tau})_{\Omega}, \ 
    F(\bm \tau)  = (\boldsymbol{F}, \boldsymbol{\tau})_{\Omega}  +  \langle\bm g_D, \boldsymbol{\tau}\,\boldsymbol{n}\rangle\textcolor{black}{_{\partial \Omega}},
$
with $\mu>0$ the fluid viscosity, and $T>0$ the final observation time. We assume that, \textcolor{black}{for all $t$, $\boldsymbol{F}(t)\in \mathbb{L}^2(\Omega)$} and %$\boldsymbol{g}_N \in \boldsymbol{L}^2(\Gamma_N)$,
$\boldsymbol{g}_D(t)\in \bm H^{\frac12}(\partial \Omega)$, and that the initial condition $\textcolor{black}{{\rm \textbf{dev}}(\boldsymbol{\sigma})(\cdot,t=0) = {\rm \textbf{dev}} (\boldsymbol{\sigma}_0), \ \text{with} \ \boldsymbol{\sigma}_0 \in \mathbb{L}^2(\Omega)}$. 
We point out that, owing to the definition of the stress space $\bm V$, the duality pairing in $F(\bm \tau)$ is taken over the whole boundary $\partial \Omega$, and not only over $\Gamma_D$.
%To ensure that this term is well defined, following \cite{Cancrini}, we assume that, for all $t$, the Dirichlet datum $\boldsymbol{g}_D=\boldsymbol{g}_D(t)$ is the trace of a function in $\boldsymbol{H}^1(\Omega)$, which, with a slight abuse of notation we still denote by $\boldsymbol{g}_D$, so that $\boldsymbol{g}_D(t)\in \bm H^{\frac12}(\partial \Omega)$. This allows us to write the duality over $\partial\Omega$ in (\ref{weak_pb}). 
For further details, \PA{see~\cite {Cancrini}}.

\subsection{Time semi-discrete formulation}
We introduce a \PA{general} semi-discrete formulation of~\eqref{weak_pb}, \PA{obtained by discretising in time}.
%Since an explicit time-stepping scheme would lead to an algebraic system with a singular matrix, 
We restrict our attention to two families of implicit
methods: the $\theta$-method and the BDF schemes.
\PA{Let $\Delta t>0$ be a time step, and let $t^n=n \Delta t$, $n=0,\dots, N_T$.} Let $\alpha = \alpha(\Delta t)$ denote the coefficient associated with the
chosen time discretisation (e.g. $\alpha=\Delta t$ for implicit Euler,  $\alpha=\Delta t/2$ for Crank--Nicolson). Then, given the initial datum $\bm \sigma^0$, the semi-discrete \PA{in time formulation reads}: for any $n=1,\dots, N_T$ find $\bm \sigma^{n}\in \mathbb{H}_{0,\Gamma_N}({\rm div}, \Omega) \PA{\approx \sigma^{n}(t^n)}$ such that
\begin{equation}\label{weak_IE}
\mathcal{M}( \bm \sigma^{n}, \bm \tau) + \alpha  \mathcal{A} (\bm \sigma^{n}, \bm \tau) = F_n^{*}(\bm \tau) \quad \quad \quad \forall \, \boldsymbol{\tau}\in \mathbb{H}_{0,\Gamma_N}({\rm div}, \Omega), 
\end{equation}
where 
%the superscript $n$ denotes the approximation/evaluation of the given quantity at time $t_n = n \Delta t$, $n=1,\dots, N_T$, and 
$F_n^{*}(\cdot)$ denotes the load functional associated with the chosen implicit time discretisation. In particular, $F_n^{*}(\cdot)$ depends on previous time steps: only on
$n-1$ in a $\theta$-method, and on multiple past steps in BDF schemes. 
%\\ Let us rewrite the forms $\mathcal{M}(\cdot,\cdot), \ \mathcal{A}(\cdot,\cdot)$ and $F_n^*(\cdot)$ in a componentwise form: 
%so that their structure remains independent of the specific space discretisation method:
%\begin{equation}\label{component_form}
%\begin{aligned}
%    & \mathcal{M}(\bm \sigma, \bm \tau) =  \mu^{-1} \Big[ \sum_{k=1}^d \Big(1-\tfrac{1}{d}\Big) \ m(\sigma_{kk}, \tau_{kk}) + \sum_{\substack{k, i=1 \\ k\neq i}}^d \Big( -\tfrac{1}{d} \ m(\sigma_{kk}, \tau_{ii}) + m(\sigma_{ki}, \tau_{ki}) \Big) \Big], 
%\\ & 
%    \mathcal{A}(\bm \sigma, \bm \tau) =  \sum_{k, i, j=1}^d a_{ij}(\sigma_{ki}, \tau_{kj}), \qquad \qquad  F_n^*(\bm \tau) =  \sum_{i, j=1}^d f_{ij}(\tau_{ij}). 
%\end{aligned}
%\end{equation}
%In this way, the formulation is kept at an abstract level, and the associated bilinear and linear forms $m(\cdot,\cdot), \ a_{ij}(\cdot,\cdot)$ and $f_{ij}(\cdot)$ %depend on the chosen numerical scheme. In the continuous case we have are defined at the continuous spatial level as follows:
%\begin{align*}
%    m(\sigma, \tau) = \int_\Omega \sigma     \ \tau \ \text{d}x, \quad \quad a_{ij}(\sigma, \tau) = \int_\Omega \partial_i \sigma \ \partial_j \tau \ \text{d}x, \quad \quad f_{ij}(\tau) = \int_\Omega F^*_{ij} \  \tau \  \text{d}x.
%\end{align*}

\subsection{Fully discrete PolyDG formulation} \label{sec:fully_discrete}
We now introduce a \PA{fully discrete} PolyDG formulation of the problem, by considering a discontinuous Galerkin scheme defined on general polygonal or polyhedral meshes (see~\cite{Antonietti2016Review} for a review paper and ~\cite{CangianiDongGeorgoulisHouston_2017} for a comprehensive monograph). Let \PA{$\mathcal{T}_h$ be a polytopal mesh and let $\kappa \in \mathcal{T}_h$ be the generic polygonal ($d = 2$) or polyhedral ($d = 3$) mesh element}. \PA{We refer the reader to \cite{Cancrini, Cangiani2022, CangianiDongGeorgoulisHouston_2017} for the main assumptions on $\mathcal{T}_h$.}  \textcolor{black}{We decompose the set of faces as $\mathcal{F} = \mathcal{F}_h^I \cup \mathcal{F}_h^D  \cup \mathcal{F}_h^N$, where $\mathcal{F}_h^I$ contains the internal faces and $\mathcal{F}_h^D$ and $\mathcal{F}_h^N$ the faces of the Dirichlet and Neumann boundaries, respectively.} 

\PA{For} \textcolor{black}{piecewise sufficiently smooth} vector- and tensor-valued fields $\bm{v}$ and $\bm{\tau}$, respectively, and for any pair of neighbouring elements $\kappa^+$ and $\kappa^-$ sharing a face $F\in \mathcal{F}_h^I$,  we introduce the jump and average operators $ [[ \bm{v} ]]  = \bm{v}^+\otimes\bm{n}^++\bm{v}^-\otimes\bm{n}^-, [[\boldsymbol{\tau}]] = \boldsymbol{\tau}^+ \boldsymbol{n}^+ +  \boldsymbol{\tau}^- \mathbf{n}^-, \
 \{\!\{\bm{v}\}\!\} = \frac{(\bm{v}^+ + \  \bm{v}^-)}{2}, \{\!\{\boldsymbol{\tau}\}\!\} = \frac{(\boldsymbol{\tau}^+  + \  \boldsymbol{\tau}^-)}{2},$
where $\otimes$ is the tensor product in $\mathbb{R}^d$, $\cdot^{\pm}$ denotes the trace on $F$ taken within $\kappa^\pm$, and $\bm{n}^\pm$ is the outer normal vector to $\partial \kappa^\pm$. 
Accordingly, on boundary faces  $F \in \mathcal{F}_h^D  \cup \mathcal{F}_h^N$, 
we set $[[\bm{v}]] = \bm{v}\otimes\bm{n}, \,\,
[[\boldsymbol{\tau}]] = \boldsymbol{\tau} \boldsymbol{n}, \,\, {\rm and }  \,\,
\{\!\{\bm{v}\}\!\} =  \bm{v}, \,\,
\{\!\{\bm{\tau}\}\!\} =  \bm{\tau}.$

Next, we \PA{define the} polynomial degree \textcolor{black}{$p_\kappa \ge 1$} associated with each element $\kappa \in \mathcal{T}_h$ and we denote by $p_h : \mathcal{T}_h \rightarrow \PA{\mathbb{N^*} = \{s \in \mathbb{N} : s \ge 1\}}$ the piecewise constant function such that $(p_h)|_{\kappa} = \textcolor{black}{p_\kappa}$. We define the discrete space
%$\boldsymbol{V}_h = [\textit{P}_{p_h} (\mathcal{T}_h)]^{d\times d}, \ \text{where} \ \ \textit{P}_{p_h} (\mathcal{T}_h) = \Pi_{\kappa \in \mathcal{T}_h} \mathbb{P}_{p_\kappa} (\kappa),$ 
\PA{$\boldsymbol{V}_h = [\Pi_{\kappa \in \mathcal{T}_h} \mathbb{P}_{p_\kappa} (\kappa)]^{d\times d}$, where $\mathbb{P}_{\ell} (\kappa)$ is the space of piecewise polynomials in $\kappa$ of total degree less than or equal to $\ell \geq 1.$} 
In the following, we use $\nabla_h \cdot$ to denote the element-wise divergence operator, and we use the short-hand notation $(\cdot,\cdot)_{\mathcal{T}_h} = \sum_{\kappa\in \mathcal{T}_h}\int_{\kappa} \cdot$ and $ \langle \cdot,\cdot \rangle_{\mathcal{F}_h} = \sum_{F\in \mathcal{F}_h}\int_{F} \cdot$.
The corresponding \PA{fully discrete} PolyDG approximation has the form: for any $n=1,\dots, N_T$ find $\bm \sigma_h^n \in \bm V_h$ such that \begin{equation}\label{weak_dg}
   \begin{cases}
\mathcal{M}^h( \bm \sigma^{n}_h, \bm \tau_h) + \alpha \mathcal{A}^h (\bm \sigma^{n}_h, \bm \tau_h) =  F_n^{*,h}(\bm \tau_h) & \forall \, \bm \tau_h \in  \bm V_h,  \\
(\bm \sigma_h^0, \bm \tau_h) = (\bm \sigma_{0,h}, \bm \tau_h)  & \forall \, \bm \tau_h \in  \bm V_h,
   \end{cases}
\end{equation}
where $\bm \sigma_{0,h}$ is the  $\bm L^2$-projection of $\bm \sigma_0$ onto  $\bm V_h$, and where for any $\bm \sigma, \bm \tau \in \bm V_h$ we have defined
\begin{align*}
    \mathcal{M}^h(\bm \sigma, \bm \tau)  &=  ( \mu^{-1} \boldsymbol{{\rm dev}}(\boldsymbol{\sigma}), \boldsymbol{{\rm dev}}(\boldsymbol{\tau}) )_{\mathcal{T}_h}, \\  
    \mathcal{A}^h(\bm \sigma, \bm \tau)  &=  (\boldsymbol{\nabla}_h\cdot\boldsymbol{\sigma}, \boldsymbol{\nabla}_h\cdot\boldsymbol{\tau})_{\mathcal{T}_h} - \langle \{\!\{\boldsymbol{\nabla}_h\cdot\boldsymbol{\sigma}\}\!\} , [[\boldsymbol{\tau}]] \rangle_
    {\mathcal{F}_h^{I,N}} 
     - \langle \{\!\{\boldsymbol{\nabla}_h\cdot\boldsymbol{\tau}\}\!\} , [[\boldsymbol{\sigma}]] \rangle_
    {\mathcal{F}_h^{I,N}}    \\
    & \qquad + \langle \gamma_e[[\boldsymbol{\sigma}]] , [[\boldsymbol{\tau}]] \rangle_
    {\mathcal{F}_h^{I,N}}. 
\end{align*}
Here, $\mathcal{F}_h^{I,N} = \mathcal{F}_h^{I} \cup \mathcal{F}_h^{N}$ and the stabilisation function $\gamma_{\PA{F}}: \mathcal{F}_h^{I,N}\rightarrow\mathbb{R}_+$ is defined as a function of the penalty coefficient $\alpha^*>0$ as follows:
\begin{equation*}\label{def:penalty}
    \gamma_{\PA{F}}(\bm x) = \begin{cases}
        \alpha^* \max_{\kappa \in \{ \kappa^+,\kappa^-\}} \frac{p_\kappa^2}{h_\kappa}, & \bm x \in {\PA{F}}, {\PA{F}} \in \mathcal{F}^I_h, {\PA{F}} \subset \partial \kappa^+ \cap \partial \kappa^-,  \\
        \alpha^* \frac{p_\kappa^2}{h_\kappa}, & \bm x \in {\PA{F}}, {\PA{F}} \in \mathcal{F}^N_h, {\PA{F}} \subset \partial \kappa \cap \Gamma_N.
    \end{cases}
\end{equation*}

\noindent To obtain the corresponding algebraic formulation, we introduce a basis $\{ \phi_i,\  i=1, \dots ,N_h \}$ \PA{for the space $\bm V_h$}, with $N_h = \dim(\bm V_h)$,  and express $\boldsymbol{\sigma}_h$ as a linear combination of the basis functions $ \phi_i$.
We denote by $M$ (resp. $A$) the matrix representation of the bilinear form  $\mathcal{M}^h(\cdot,\cdot)$ (resp. $\mathcal{A}^h(\cdot, \cdot)$), and by $\bm f^{*}$ the vector representation of the linear functional $ F_n^{*,h}(\cdot)$. \textcolor{black}{Although $\bm \sigma_h^{n}$ and $\bm f^{*}$ depend on $n$, we will focus on the solution of the linear
system at a fixed time step and therefore omit this dependence.} The algebraic formulation of \eqref{weak_dg} reduces to: given $\bm x_0 = \bm \sigma^0_h$, for any $n=1,\dots, N_T$ find $\bm x = \bm \sigma_h^{n}$ such that
\begin{equation} \label{pb_study}
A^* \ \bm x =  \bm f^{*}.
\end{equation}
Here, we have introduced $A^* = M + \alpha A$, which corresponds to $\mathcal{A}^{*,h}(\cdot, \cdot) = \mathcal{M}^h(\cdot, \cdot) + \alpha \mathcal{A}^h(\cdot, \cdot)$, defining a coercive bilinear form. 

\begin{remark}\label{remark1}
    \PA{We recall} the main \PA{results} from the error analysis of the \PA{fully discrete} PolyDG scheme \cite{Cancrini}. Let the exact solution $\bm \sigma$ be sufficiently smooth, and let $\bm \sigma_h^{n}$ be the solution of \eqref{pb_study} with $\alpha = \Delta t$ (implicit Euler) and a sufficiently large penalty coefficient $\alpha^*$. If \PA{the mesh size $h$ and polynomial degree distribution $p$} are quasi-uniform, the error in the energy norm satisfies $\| \bm \sigma -\bm \sigma_h \|_{E} \sim \Delta t + h^p$. 
\end{remark}

\section{The deflation approach} \label{sec:review_deflated}
\PA{System} (\ref{pb_study}) inherits a specific algebraic structure
from the pseudo-stress formulation. We only recall here what is needed in
the following, and refer to \cite{Cancrini_deflated} for a complete analysis. 
%\subsection{Kernel of the dev-dev operator} \label{sec:kernelM}
The matrix $M$ associated with the dev-dev bilinear form $\mathcal{M}^h(\cdot,\cdot)$ is
only symmetric positive semi-definite: in particular~$\mathbf{S}^h=\ker(\mathcal{M}^h)=\{ \bm \sigma \in \bm {V}_h \ | \  \sigma_{ii} = \sigma_{jj} \ \ \forall i,j = 1,\dots,d,
        \ \ \text{and } \ \sigma_{ij} = 0 \ \text{ for } i \neq j  \}.$ Since $\ker(\mathcal{M}^h)\cap\ker(\mathcal{A}^h)=\{0\}$, the matrix $A^*$ in~(\ref{pb_study}) is symmetric and positive
definite \cite{Cancrini}. However, the singular modes in $\mathbf{S}^h$ cause the condition number of $A^*$ to scale as $\mathcal{O}(1/\Delta t)$.
Let $V\in\mathbb{R}^{N_h\times m}$ be a matrix whose columns form a basis of
$\mathbf{S}^h$, namely $\mathrm{span}(V)=\ker(M)$. Then, in our previous work \cite{Cancrini_deflated}, we proved that the reduced matrix
$V^\top A^*V$ is the stiffness
matrix of a discrete Laplacian.
%\subsection{Deflation approach} \label{review_deflated}
The $\mathcal{O}(1/\Delta t)$ growth of the condition number slows down
Krylov solvers such as CG and GMRES as $\Delta t$ decreases~\cite{CancriniCiaramella, Ciaramella}. \textcolor{black}{As recalled in Remark~\ref{remark1}, balancing spatial and temporal discretisation errors requires choosing $\Delta t\sim h^p$, making this effect particularly relevant upon mesh refinement.} To mitigate this issue, we adopt the
deflation framework of \cite{Kahl}, applicable to generic Krylov methods
(see also \cite{Dostl1988ConjugateGM, Fank2001, Gaul2013, Nicolaides, Saad2000}),
with deflation subspace $\mathbf{S}=\ker(M)$. With
$\pi_{A^*}(\mathbf{S})=V(V^\top A^*V)^{-1}V^\top A^*$ the $A^*$-orthogonal
projector onto $\mathbf{S}$, the solution $\bm x$ of (\ref{pb_study}) is
\begin{align}\label{x_defl}
   \bm x = (I-\pi_{A^*}(\mathbf{S})) \ \hat{\bm x} + V(V^\top A^*V)^{-1}V^\top  \bm f^{*},
\end{align}
where $\hat{\bm x}$ solves the \textit{deflated linear system}
\begin{equation} \label{defl_sys}
    A^*(I-\pi_{A^*}(\mathbf{S})) \ \hat{\bm x} = (I-\pi_{A^*}(\mathbf{S}))^\top \bm f^{*}.
\end{equation}
As shown in \cite{Kahl}, $A^*(I-\pi_{A^*}(\mathbf{S})) = (I-\pi_{A^*}(\mathbf{S}))^\top A^* = (I-\pi_{A^*}(\mathbf{S}))^\top A^*(I-\pi_{A^*}(\mathbf{S}))$, then the matrix $A^*(I-\pi_{A^*}(\mathbf{S}))$ is symmetric positive semi-definite. 
%and so we can apply the CG method. 
\textcolor{black}{Matrix singularity poses no obstacle to the Krylov iteration, provided that (\ref{defl_sys}) is consistent, which has been 
verified in \cite[Lemma~2.1]{Kahl}.} Hence, Krylov methods such as CG or GMRES can be applied to~(\ref{defl_sys}): deflated CG (resp.\ GMRES) is the standard CG (resp.\ GMRES)
applied to (\ref{defl_sys}).
Each application of the deflated operator to a vector \textcolor{black}{$\bm w$} requires solving
the \textit{inner linear system}
\begin{align}\label{inner}
  \textcolor{black}{(V^\top A^*V) \ \bm z = V^\top A^* \ \bm w.}
\end{align}
%where $\bm r_{k+1}$ is the current residual, and $\bm z_{k+1}$ is the solution of the inner system.
%\textcolor{black}{where $\bm w$ denotes the vector to which the operator is applied.}
When $\dim(\mathbf{S})$ is large, it is reasonable to solve (\ref{inner}) approximately. In our tests we use
a multigrid W-cycle with a Restricted Additive Schwarz (RAS) smoother
\cite{Cancrini_deflated}. Since deflation methods may react strongly to the
accuracy of the inner solver \cite{Kahl, Nabben2006}, we control it as
follows. The outer iteration stops when
$\|\boldsymbol r_i\|_2 \le \tau\, \|\boldsymbol f^*\|_2 = \varepsilon$, and the
inner iteration when $\|\boldsymbol r_i^{c}\|_2 \le \tau^c\, \|\boldsymbol f^c\|_2$, where the superscript $c$ denotes the inner system. We consider the fixed tolerance of 
\cite{Nabben2006},
\begin{equation}\label{fixed_tol}
\tau^c = \varepsilon\, c_F,
\qquad 0 < c_F \le 1,
\end{equation}
and the adaptive tolerance of \cite{Kahl},
\begin{equation}\label{tol}
    \tau^c = c_A\, \frac{\varepsilon}{\|\boldsymbol r_i\|}, \qquad c_A>0,
\end{equation}
which is based on the observation that \PA{high inner accuracy} is crucial
mainly during the first outer iterations and can be relaxed afterwards.

\section{Krylov subspace methods for the deflated system}
\label{sec:krylov}
\PA{In this section we introduce two approaches to solve the inner system~(\ref{inner}). We first consider the case in which the inner system~(\ref{inner}) is solved exactly by a direct solver, referred to as \emph{exact deflation}}. With \emph{exact deflation}, the operator is fixed and the classical theory of CG and GMRES applies. \PA{Next, we consider the inner system~(\ref{inner}) solved approximately, referred to as the \emph{inexact deflation}, where an approximate solution is obtained, for instance, by multigrid methods.} With \PA{\emph{inexact deflation}}, the approximate evaluation of the projector $\pi_{A^*}(\mathbf{S})$ makes the effective operator iteration-dependent, potentially affecting the conjugacy properties underlying standard CG. This motivates the use of flexible Krylov methods, which \PA{accommodate iteration-dependent operators} or preconditioners.

\subsection{\PA{\emph{Exact deflation}}}
\label{sec:exact-inner}

We first consider the case in which the inner system~(\ref{inner}) is solved exactly by a direct solver. The resulting deflated operator is fixed, providing a baseline for the inexact case discussed in Section~\ref{sec:inexact-inner}.
%\subsubsection{Theoretical comparison of CG and GMRES}
%\label{subsec:cg-vs-gmres}
Consider the linear system $A \bm x = \bm b$, then for a fixed symmetric positive definite (SPD) operator $A$, CG and GMRES generate iterates in the same Krylov subspace,
$\bm{x}_0+\mathcal{K}_k(A,\bm{r}_0)$, but minimise different quantities. In particular, CG minimises the error $\bm e_k ^{\mathrm{CG}} = \bm{x}-\bm{x}_k^{\mathrm{CG}}$ in the energy norm,
$
\|\bm e_k ^{\mathrm{CG}} \|_A
=
\min_{\tilde{\bm{x}}\in\bm{x}_0+\mathcal{K}_k(A,\bm{r}_0)}
\|\bm{x}-\tilde{\bm{x}}\|_A,
$
whereas GMRES \PA{minimises} the Euclidean norm of the residual,
$
\|\bm{r}_k^{\mathrm{GMRES}}\|_2
=
\min_{\tilde{\bm{x}}\in\bm{x}_0+\mathcal{K}_k(A,\bm{r}_0)}
\|\bm{b}-A\tilde{\bm{x}}\|_2.
$
These optimality properties imply
$
\|\bm e_k ^{\mathrm{CG}}\|_A
\leq
\|\bm e_k ^{\mathrm{GMRES}}\|_A
\ \text{and} \
\|\bm{r}_k^{\mathrm{GMRES}}\|_2
\leq
\|\bm{r}_k^{\mathrm{CG}}\|_2.
$
Thus, neither method is uniformly superior: CG is optimal in the energy norm of the error, whereas GMRES is optimal in the Euclidean norm of the residual. These properties motivate their comparison in the deflated system. 
%We also recall that a direct substitution gives two exact identities: $ ||\bm{r}_k||_{A^{-1}}^2 = \bm{r}_k^\top A^{-1}\bm{r}_k = \bm{e}_k^\top A\bm{e}_k = ||\bm{e}_k||_A^2 , \ ||\bm{e}_k||_{A^2}^2 = \bm{e}_k^\top A^2\bm{e}_k = ||A\bm{e}_k||_2^2 = ||\bm{r}_k||_2^2 ,$ where $\bm e_k = \bm x - \bm x_k$, and $\bm{r}_k = \bm{b}-A\bm{x}_k = A\bm{e}_k$.

\subsection{\PA{\emph{Inexact deflation}}} \label{sec:inexact-inner}
 
We now consider the inner system~(\ref{inner}) solved approximately by a multigrid W-cycle with RAS smoother and fixed (\ref{fixed_tol}) or adaptive (\ref{tol}) tolerance (implementation details are provided in \cite{Cancrini_deflated}). The resulting inexactness may affect the outer Krylov iteration in two different ways, depending on how deflation is incorporated into the method. Let $\widetilde{\pi}_i$ denote the approximation of $\pi_{A^*}(\mathbf{S})$ at the $i$-th application.

\begin{itemize}
\item \textcolor{black}{\emph{Inexact operator (\mbox{FCG-KR}).} The Krylov method is applied to the deflated system~(\ref{defl_sys}), where each matrix-vector product involves the iteration-dependent operator $
A_i=A^*(I-\widetilde{\pi}_i).$ The method retains the idea of CG applied directly to the deflated system, while explicitly enforcing orthogonality at each iteration.}

\item \textcolor{black}{\emph{Variable preconditioner (\mbox{FCG-N}).} The Krylov method is applied to the original system (\ref{pb_study}), with the fixed operator $A^*$ and the iteration-dependent right preconditioner $B_i=I-\widetilde{\pi}_i$. This approach follows the flexible preconditioning framework, similarly to FGMRES, by accommodating a preconditioner that varies across iterations.}
\end{itemize}
The two formulations coincide when the inner system is solved exactly, but lead to different algorithms under inexact solvers. First of all, we consider flexible CG for a variable operator, motivated by the suggestion of Kahl and Rittich in \cite{Kahl} to explicitly orthogonalise the search directions when
conjugacy is affected by inexact operator applications. Then, we also investigate flexible CG for a variable preconditioner~\cite{Notay} and flexible GMRES~\cite{Ciaramella}. %These methods form the basis of the numerical comparison in the following sections.

\subsubsection{Flexible CG for a variable operator (\mbox{FCG-KR})}
\label{sec_FCG_KR}
When the inner system is solved inexactly, the applied deflated operator
$
A_i=A^*(I-\widetilde{\pi}_i)
$
may vary between iterations, potentially compromising the conjugacy
of the search directions. To address this issue, we consider a flexible CG method, denoted \mbox{FCG-KR}, motivated by the
reorthogonalisation strategy discussed by Kahl and Rittich in~\cite{Kahl}.
%Unlike FCG, which accommodates a variable preconditioner for a fixed SPD operator, 
\mbox{FCG-KR} is applied directly to the deflated system (\ref{defl_sys}) with
an iteration-dependent operator.
At each iteration, the new search direction is orthogonalised against
all previously generated directions, as detailed in
Algorithm~\ref{algoFCG_KR}.
%In our work, the method is applied to the deflated system (\ref{defl_sys}). 
The full orthogonalisation increases computational and memory costs
with the number of iterations, but provides a reference approach for
assessing the robustness of CG under inexact operator applications.

\begin{algorithm}
\caption{ \texttt{\mbox{FCG-KR}} (Flexible CG method for a variable operator)}\label{algoFCG_KR}
\begin{small}
\begin{algorithmic}[1]
\STATE Input: rhs $\bm b$, initial guess $\bm x_0$, tolerance tol, map $(\bm d, \text{tol}) \to A(\bm d, \text{tol})$, max iterations $i_{\max}$
\STATE Output: solution $\bm x$
%\vspace{0.2em}
\STATE $\bm r_0 = \bm b - A( \bm x_0, \text{tol})$;

%\FOR{$i = 0,1, \dots$}
\WHILE{\textcolor{black}{$i < i_{\max}$ and $\|\bm r_i\| > \text{tol}\,\|\bm r_0\|$}}    
    %\IF{$i=0$}
     
    %\STATE $m_i = 0$; 
%\ELSE \STATE $m_i = \max\{1, \text{mod}(i, m_{\max}+1)\}$;
  
    %\ENDIF

    %\STATE $m_i = i$;
    
    %\STATE $\bm w_i = \bm r_i$;
     \vspace{0.2em}
    \STATE $\bm d_i = \bm r_i - \sum_{k=0}^{i-1} \frac{(\bm r_i, \ A( \bm d_k, \text{tol}))}{(\bm d_k, \ A( \bm d_k, \text{tol}))} \ \bm d_k$;
    \vspace{0.2em}
    \STATE $\alpha_i = \frac{(\bm d_i, \ \bm r_i)}{(\bm d_i, \ A( \bm d_i, \text{tol}))}$;
    \vspace{0.2em}
    \STATE $\bm x_{i+1} = \bm x_i + \alpha_i \ \bm d_i$;
    
    \STATE $\bm r_{i+1} = \bm r_i - \alpha_i  \ A( \bm d_i, \text{tol})$;
    
    \STATE $i = i+1$;
   
\ENDWHILE
\end{algorithmic}
\end{small}
\end{algorithm} 

\subsubsection{Flexible CG for a variable preconditioner (\mbox{FCG-N})} \label{sec_FCG_N}
\mbox{FCG-N} is the flexible CG method proposed by Notay in~\cite{Notay}, which accommodates a variable
preconditioner while the system matrix $A$ remains fixed and SPD.
At iteration $i$, the preconditioned residual is orthogonalised in
the $A$-inner product against a selected set of previous search
directions. The number of directions retained is controlled by the
truncation parameter $m_i$; Algorithm~\ref{algoFCG} used here follows
Algorithm~2.1 in~\cite{Notay}. In this work, we only focus on the untruncated variant, \mbox{FCG-N($\infty$)}, in which all previously
generated directions are retained, yielding full orthogonalisation (i.e., by choosing $m_i = i$ in Algorithm~\ref{algoFCG}).
Other truncation and restart strategies are described in~\cite{Notay}.
In our setting, \mbox{FCG-N($\infty$)} is applied to
the original system (\ref{pb_study}), with $A=A^*$ and the variable preconditioner
$\mathcal{B}=I-\widetilde{\pi}_i$.

\begin{algorithm}
\caption{ \texttt{FCG-N} (Flexible CG method for a variable preconditioner)}\label{algoFCG}
\begin{small}
\begin{algorithmic}[1]
\STATE Input: rhs $\bm b$, initial guess $\bm x_0$, tolerance tol, SPD operator $A$, preconditioner $\mathcal{B}$, max iterations $i_{\max}$
\STATE Output: solution $\bm x$
%\vspace{0.2em}
\STATE $\bm r_0 = \bm b - A  \ \bm x_0$;

%\FOR{$i = 0,1, \dots$}
\WHILE{\textcolor{black}{$i < i_{\max}$ and $\|\bm r_i\| > \text{tol}\,\|\bm r_0\|$}}   
    %\IF{$i=0$}
     
    %\STATE $m_i = 0$; 
%\ELSE \STATE $m_i = \max\{1, \text{mod}(i, m_{\max}+1)\}$;
  
    %\ENDIF

    %\STATE $m_i = i$;
    
    \STATE $\bm w_i = \mathcal{B}(\bm{r}_i)$;
    
    \STATE $\bm d_i = \bm w_i - \sum_{k=i - m_i}^{i-1} \frac{(\bm w_i, \ A \ \bm d_k)}{(\bm d_k, \ A \ \bm d_k)} \ \bm d_k$;
    \vspace{0.2em}
    \STATE $\alpha_i = \frac{(\bm d_i, \ \bm r_i)}{(\bm d_i, \ A \ \bm d_i)}$;
    \vspace{0.2em}
    \STATE $\bm x_{i+1} = \bm x_i + \alpha_i \ \bm d_i$;
    
    \STATE $\bm r_{i+1} = \bm r_i - \alpha_i  \ A \ \bm d_i$;

    \STATE $i = i+1$;
   
\ENDWHILE
\end{algorithmic}
\end{small}
\end{algorithm} 

%\begin{remark}
%We note that \mbox{FCG-KR} applied to the deflated system and \mbox{FCG-N($\infty$)} applied to the original system with deflation incorporated into the preconditioning step are equivalent when the inner problem is solved exactly; see Appendix~\ref{appA} for the proof.
%\end{remark}

We establish the equivalence between \mbox{FCG-KR} applied to the deflated
system~(\ref{defl_sys}) and \mbox{FCG-N($\infty$)} applied to the original
system~(\ref{pb_study}) with deflation incorporated into the
preconditioning step, assuming an exact inner solver.
Let $\bm x_C=V(V^\top A^*V)^{-1}V^\top\bm f^*$,
$P=I-\pi_{A^*}(\mathbf S)$, $\hat A=A^*P$ and
$\hat{\bm b} = P^\top \bm f^* =\bm f^*-A^*\bm x_C=: \bm r_C$. Then $
\bm x=\bm x_C+P\hat{\bm y}$ is the solution of~(\ref{pb_study}), and $\hat A\hat{\bm y}=\hat{\bm b}$ is the deflated system ~(\ref{defl_sys}).
By the definition of $P$ and the symmetry of $A^*$, we have
\begin{equation}\label{eq:proj_properties}
P^\top A^*P=P^\top A^*=A^*P,\qquad
V^\top A^*P=0.
\end{equation}
Moreover, $V^\top\hat{\bm b}=0$ and
$P^\top\bm u=\bm u$ whenever $V^\top\bm u=0$. 
\textcolor{black}{We denote by $\{\bm x_i,\bm r_i,\bm d_i\}_{i\geq 0}$ the iterates, residuals, and search directions generated by \mbox{FCG-N($\infty$)} (as defined in Algorithm~\ref{algoFCG}), and by $\{\hat{\bm y}_i,\hat{\bm r}_i,\hat{\bm d}_i\}_{i\geq 0}$ the corresponding quantities generated by \mbox{FCG-KR} (as defined in Algorithm~\ref{algoFCG_KR}). The corresponding step sizes are denoted by $\alpha_i$ and $\hat\alpha_i$, respectively.}

\begin{theorem}[Equivalence with an exact inner solver]
\label{thm:equivalence}
Let $\hat{\bm y}_0$ be the initial guess for \mbox{FCG-KR} and initialise
\mbox{FCG-N($\infty$)} with $\bm x_0=\bm x_C+P\hat{\bm y}_0$.
Assuming both methods are well defined, for every iteration $i\geq0$ the following hold
\[
\bm r_i=\hat{\bm r}_i,\qquad
\bm d_i=P\hat{\bm d}_i,\qquad
\alpha_i=\hat\alpha_i,\qquad
\bm x_i=\bm x_C+P\hat{\bm y}_i.
\]
\end{theorem}

\begin{proof}
We proceed by induction. By the initialisation,
$
\bm r_0=\bm f^*-A^*\bm x_0
=\hat{\bm b}-\hat A\hat{\bm y}_0
=\hat{\bm r}_0,$ and 
$\bm d_0=P\bm r_0=P\hat{\bm d}_0.$
Suppose that $\bm r_i=\hat{\bm r}_i$ and
$\bm d_k=P\hat{\bm d}_k$ for $k<i$. %Since $V^\top\hat{\bm b}=0$ and $V^\top\hat A=0$, the residuals and search directions generated by EO-CG satisfy $V^\top\hat{\bm r}_i=V^\top\hat{\bm d}_i=0$.
Using~(\ref{eq:proj_properties}), the orthogonalisation
coefficients in the two methods (see Algorithms \ref{algoFCG_KR} and  \ref{algoFCG}) coincide, since
\[
\begin{aligned}
(\bm w_i,A^*\bm d_k)
&=(P\hat{\bm r}_i,A^*P\hat{\bm d}_k)
=(\hat{\bm r}_i,\hat A\hat{\bm d}_k),\quad 
(\bm d_k,A^*\bm d_k)
=(P\hat{\bm d}_k,A^*P\hat{\bm d}_k)
=(\hat{\bm d}_k,\hat A\hat{\bm d}_k),
\end{aligned}
\]
where $\bm w_i=P\bm r_i$. Therefore,
$\bm d_i=P\hat{\bm d}_i$ and
$A^*\bm d_i=\hat A\hat{\bm d}_i$.
From (\ref{eq:proj_properties}), $V^\top\hat A=0$ and $V^\top\hat{\bm b}=0$, and then $V^\top\hat{\bm r}_i=V^\top\hat{\bm d}_i=0$. Furthermore, $V^\top\hat{\bm r}_i=0$ implies
$P^\top\hat{\bm r}_i=\hat{\bm r}_i$, and then
\[
\begin{aligned}
(\bm d_i,\bm r_i)
&=(\hat{\bm d}_i,\hat{\bm r}_i),\quad
(\bm d_i,A^*\bm d_i)
=(\hat{\bm d}_i,\hat A\hat{\bm d}_i),
\end{aligned}
\]
so that $\alpha_i=\hat\alpha_i$ (see Algorithms \ref{algoFCG_KR} and  \ref{algoFCG}). The residual and iterate
updates therefore yield
$
\bm r_{i+1}=\hat{\bm r}_{i+1},\
\textcolor{black}{\bm x_{i+1} = x_i + \hat\alpha_i P \bm{\hat d}_i
=\bm x_C+P\hat{\bm y}_{i+1},}
$
completing the induction.
\end{proof}
%In particular, the two methods produce the same residual norms and thus the same iteration counts for any stopping criterion based on the residual.
When the inner problem is solved inexactly, the projector $P$ is replaced
by an iteration-dependent approximation $\widetilde P_i$. In general,
$\widetilde P_i^\top A^*\widetilde P_i\neq A^*\widetilde P_i$ and
$V^\top A^*\widetilde P_i\neq0$, so the identities (\ref{eq:proj_properties}) used in the proof
no longer hold. 
%Moreover, EO-CG applies the approximate operator $A^*\widetilde P_i$, whereas FCG($\infty$) applies $A^*$ to directions constructed using $\widetilde P_i$. Their residuals also differ: EO-CG updates the residual of the perturbed system, while FCG($\infty$) maintains the true residual of the original system. 
Therefore, the
two methods are not equivalent in general when the inner solver is
inexact, consistently with the numerical results in
Section~\ref{sec:inexact-numerics}.

\subsubsection{Flexible GMRES (FGMRES)}
\label{subsec:fgmres}

FGMRES extends right-preconditioned GMRES to variable preconditioners \cite{Ciaramella,Saad1993} . At iteration $k$,
it stores the preconditioned vector
$\bm{z}_k=M_k^{-1}\bm{q}_k$ in
$Z_k$. The Arnoldi relation
$
AZ_k=Q_{k+1} H_k
$
then holds for any sequence of preconditioners, provided that $A$
is fixed and applied exactly. Solving the associated least-squares
problem gives
$
\bm{x}_k = \bm{x}_0 + Z_k\bm{y}_k,
\
\bm{y}_k = \arg\min_{\bm{y}\in\mathbb{R}^k}
\left\|\|\bm{r}_0\|\bm{e}_1-H_k\bm{y}\right\|,
$
so the residual is minimised over
$\bm{x}_0+\operatorname{span}(Z_k)$. The FGMRES scheme is reported in Algorithm~\ref{algoFGMRES}. In our work, we apply FGMRES to the original system (\ref{pb_study}), with $A=A^*$ fixed and
SPD, and treat deflation as a variable right preconditioner,
$M_k^{-1}=I-\widetilde{\pi}_k$. 
%Unlike EO-CG, this formulation keeps the system operator fixed; unlike FCG, it minimizes the Euclidean norm of the residual over the flexible search space.

\begin{algorithm}
\caption{\textcolor{black}{\texttt{FGMRES} (Flexible Generalized Minimal Residual method)}}
\label{algoFGMRES}
\begin{small}
\begin{algorithmic}[1]
\STATE Input: operator $A$, rhs $\bm b$,
  initial guess $\bm {x}_0$, tolerance tol, variable preconditioners $M_k^{-1}$
\STATE Output: solution $\bm x$

\STATE $\bm{r}_0 = \bm{b} - A\bm{x}_0;$ 
       $\ \bm{q}_1 = \bm{r}_0/\|\bm{r}_0\|;$ $\ k=1$;
\STATE  $\bm{z}_k = M_k^{-1}\bm{q}_k$;
\STATE  $\bm{w} = A\bm{z}_k$;
\FOR{$j=1,\ldots,k$} 
    \STATE  $h_{j,k} = \bm{w}^\top\bm{q}_j$;
    \STATE  $\bm{w} = \bm{w} - h_{j,k}\bm{q}_j$;
\ENDFOR
\STATE  $h_{k+1,k} = \|\bm{w}\|;$
       $\ \bm{q}_{k+1} = \bm{w}/h_{k+1,k}$;
\STATE Define $Z_k = [\bm{z}_1,\ldots,\bm{z}_k]$;
\STATE $
\bm{y}_k = \arg\min_{\bm{y}\in\mathbb{R}^k}
\left\|\|\bm{r}_0\|\bm{e}_1-H_k\bm{y}\right\|;$
\STATE  $\bm{x}_k = \bm{x}_0 + Z_k\bm{y}_k;$ 
       $\ \bm{r}_k = \bm{b} - A\bm{x}_k$;
\IF{\textcolor{black}{$\|\bm{r}_k\| > \text{tol} \ \|\bm{r}_0\|$}}
    \STATE Update $k=k+1$ and go to Step 4.
\ENDIF
\end{algorithmic}
\end{small}
\end{algorithm}

%\begin{algorithm}
%\caption{\texttt{FGMRES} (Flexible Generalized Minimal Residual method)}
%\label{algoFGMRES}
%\begin{small}
%\begin{algorithmic}[1]
%\STATE Input: operator $A$, rhs $\bm b$,
%  initial guess $\bm {x}_0$, dimension of the Krylov subspace $m$,
%  variable preconditioners $M_j^{-1}$
%\STATE Output: solution $\bm x$

%\STATE $\bm r_0 = \bm b - A\bm x_0$; \ \ 
%       $\beta = \|\bm r_0\|; \ \ 
%       \bm v_1 = \bm r_0/\beta$;

%\FOR{$j = 1,\dots,m$}
%\WHILE{\textcolor{black}{$j<m$ and $\|\bm r_i\| > \text{tol}\,\|\bm r_0\|$}}

%  \STATE $\bm z_j = M_j^{-1}\bm v_j$;

% \STATE $\bm w_j = A\bm z_j$;

%  \FOR{$i = 1,\dots,j$}
%    \STATE $h_{i,j} = (\bm w_j, \bm v_i$);
%    \STATE $\bm w_j = \bm w_j - h_{i,j}\bm v_i$;
%  \ENDFOR

%  \STATE $h_{j+1,j} = \|\bm w_j\|$;

%  \IF{$h_{j+1,j} = 0$}
%    \STATE $m = j$ and go to line 17;
%  \ENDIF

%  \STATE $\bm v_{j+1} = \bm w_j/h_{j+1,j}$;

%\ENDWHILE

%\STATE Define the $(m+1)\times m$ Hessenberg matrix $\widetilde H_m = \{h_{i,j}\}_{1\leq i\leq m+1,\ 1\leq j\leq m}$ and $Z_m=[\bm z_1\ \bm z_2\ \cdots\ \bm z_m]$;

%\STATE Solve the least squares problem by computing $\bm y_m$, the minimiser of $||\beta\bm e_1-\widetilde H_m\bm y||$ and \\ $\bm x_m = \bm x_0 + Z_m\bm y_m$;

%\STATE Compute the solution $\bm x = \bm x_0 + Z_m\bm y$;
%\end{algorithmic}
%\end{small}
%\end{algorithm}
%With an exact inner solve, FGMRES coincides with deflated GMRES. 

\section{Numerical results}
\label{sec:numerics}

%As discussed in Section~\ref{sec:review_deflated}, each application of the deflated operator requires solving the inner system (\ref{inner}), either exactly, by using a direct solver, or approximately, by using for example a multigrid W-cycle with fixed (\ref{fixed_tol}) or adaptive (\ref{tol}) tolerance.
%With \emph{exact deflation}, the operator is fixed and the classical theory of CG and GMRES applies. With \PA{\emph{inexact deflation}}, the approximate evaluation of the projector $\pi_{A^*}(\mathbf{S})$ makes the effective operator iteration-dependent, potentially affecting the conjugacy properties underlying standard CG. 
%This motivates the use of flexible Krylov methods, which \PA{accommodate iteration-dependent operators} or preconditioners.
In this section, we first examine \emph{exact deflation}, comparing the numerical performance of CG and GMRES, and then consider \PA{\emph{inexact deflation}} with fixed and adaptive inner tolerances, focusing on the behaviour of standard and flexible Krylov methods.

\subsection{Numerical setting}
%\label{sec:numerics}
Numerical results are presented for two-dimensional cases ($d=2$). We perform all computations with the open-source MATLAB library \texttt{lymph}~\cite{lymph2024}. We consider $\Omega=(0,1)^2$ and the exact solution 
$
\boldsymbol{\sigma}(\bm x,t) = \sin(2t) \begin{bmatrix}\sin(\pi x)\sin(\pi y), \ 0,  \ 0,  \ -\sin(\pi x)\sin(\pi y)\end{bmatrix}^\top$, with $\boldsymbol F$ and the boundary data derived accordingly. \PA{We impose Dirichlet conditions on the top and right boundaries and Neumann conditions on the remaining ones}. We set $\mu=1$, $\alpha^*=10$, $p=3$, and $\alpha=\Delta t$, corresponding to the implicit Euler scheme. We consider four sets of polygonal meshes, whose finest levels comprise 512 ($h_{1}$), 1024 ($h_{2}$), 2048 ($h_{3}$), and 4096 ($h_{4}$) elements. The corresponding mesh sequences are non-nested: each coarse mesh is generated independently of the finer one, with approximately $1/4$ of its elements (see, e.g.,~\cite{AntoniettiSarti2014, Antonietti2017VcycleMA, Cancrini_deflated}). The grey-shaded entries in the tables identify regimes in which time and space discretisation errors are balanced, according to Remark~\ref{remark1}.

\subsection{\emph{Exact deflation}: deflated CG and deflated GMRES}\label{sec:exact-numerics}

\begin{figure}[htbp]
\footnotesize

    \centering
    % Prima sottofigura (a)
    \begin{subfigure}[b]{0.48\textwidth}
        \centering
        \includegraphics[width=\linewidth]{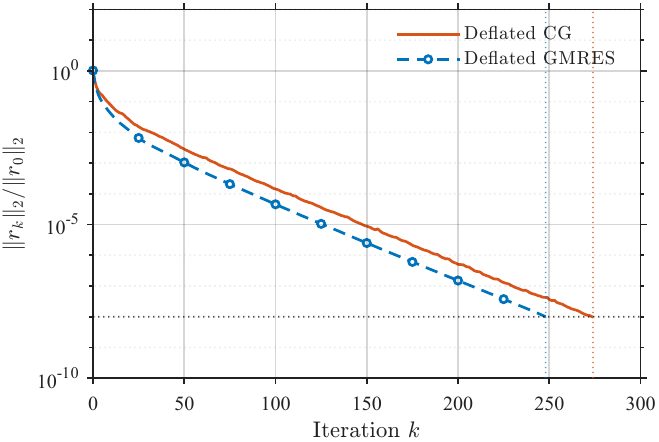}
       \end{subfigure}
    \hfill
    % Seconda sottofigura (b)
    \begin{subfigure}[b]{0.48\textwidth}
        \centering
        \includegraphics[width=\linewidth]{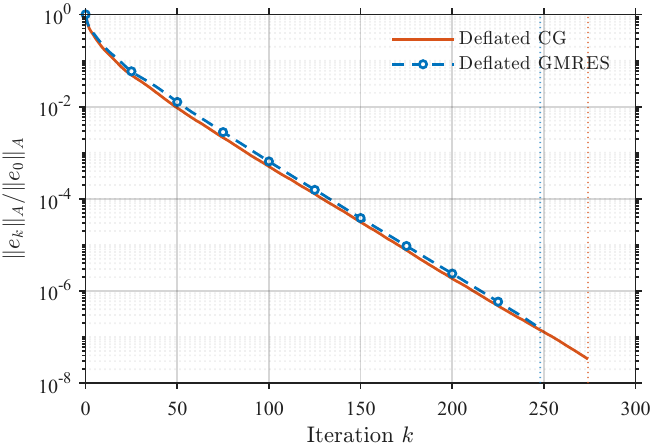}
    \end{subfigure}
    
    % Didascalia globale dell'intera figura
    \caption{Convergence histories of deflated CG and deflated GMRES, for $h_2$ and $\Delta t=10^{-5}$. Left: \PA{normalised} Euclidean residual norm. Right: \PA{normalised} energy norm of the error.}
    \label{fig:residuals}
\end{figure}

We first compare standard CG and deflated CG with the inner system~(\ref{inner}) solved exactly, to isolate the effect of deflation. Table~\ref{tab:DCGsolvers} reports iteration counts, together
with the ratio of
computational times $r=T_{\rm CG}/T_{\rm dCG}$, for a relative residual tolerance of $10^{-8}$, averaged over 10 tests with randomly perturbed initial conditions. Each test solves the system~(\ref{pb_study}) at a single time step. Table~\ref{tab:DCGsolvers} shows that the CG iteration counts increase with mesh refinement ($h \to 0$) and grow inversely proportional to $\sqrt{\Delta t}$ as $\Delta t \to 0$, \textcolor{black}{in agreement with the classical CG estimate $n_{\rm it}=O(\sqrt{\kappa(A^*)})$ and the scaling $\kappa(A^*)=O(1 / \Delta t)$}.
%\textcolor{black}{; the reported runtimes follow the same trend, so that the growth in computational cost directly mirrors the growth in iteration count.} 
In contrast, the deflated CG method yields dramatically fewer iterations 
%\PA{fewer iterations dramatically}
%\textcolor{black}{, and correspondingly lower runtimes,} 
as $\Delta t \to 0$, confirming the effectiveness of the deflation strategy. This improvement is also reflected in the computational
times, with the deflated CG method becoming increasingly advantageous
as $\Delta t$ decreases.
Table~\ref{tab:DCGsolvers} also reports the iteration counts for deflated GMRES. 
\textcolor{black}{Although GMRES generally requires fewer iterations than deflated CG, its iterations are more expensive due to the orthogonalisation process and the storage of the Krylov basis. In contrast, CG exploits the symmetry of the deflated operator through a short recurrence, requiring only $O(n)$ storage (with \(n\) denoting the system dimension), compared with $O(kn)$ for GMRES, whose cost increases with the iteration count \(k\).}
%Compared with deflated CG, GMRES generally requires fewer iterations; however, each iteration entails additional computational costs associated with the \PA{orthogonalisation} and storage of the Krylov basis, so iteration counts alone do not provide a direct comparison of computational efficiency. Indeed, since the deflated operator is fixed and symmetric, CG relies on a short recurrence and requires $O(n)$ storage (where \(n\) denotes the dimension of the system) independent of the iteration count $k$, whereas GMRES stores the whole Krylov basis, i.e.\ $O(kn)$, and its cost per iteration grows linearly with $k$. 
To further investigate their convergence \PA{behaviour}, Figure~\ref{fig:residuals} compares the normalised Euclidean residual norms and the A-norms of the errors for $h_2$ and $\Delta t=10^{-5}$. GMRES achieves a smaller Euclidean residual, whereas CG yields a smaller error in the energy norm, which is \PA{consistent} with their respective optimality properties.
%Table~\ref{tab:DCGsolvers} reports also the corresponding results for deflated GMRES: compared with deflated CG, GMRES generally requires fewer iterations, but its runtimes are higher, reflecting the cost of orthogonalisation and storage. Thus, iteration counts alone do not capture the relative computational efficiency of the two methods.
\begin{table}[t]
\centering
\footnotesize
\caption{Iteration counts for CG and deflated CG, ratio of
computational times $r = T_{\rm CG}/T_{\rm dCG}$, and iteration counts for deflated GMRES.
Grey-shaded entries indicate pairs \((h,\Delta t)\) for which spatial and temporal discretisation errors are comparable (see Remark~\ref{remark1}).}
\label{tab:DCGsolvers}
\renewcommand{\arraystretch}{1.05}
\setlength{\tabcolsep}{0.5pt}

\begin{tabular}{c|cccc|cccc|cccc|cccc}
\hline
& \multicolumn{4}{c|}{$h_1$}
& \multicolumn{4}{c|}{$h_2$}
& \multicolumn{4}{c|}{$h_3$}
& \multicolumn{4}{c}{$h_4$} \\
\hline
$\Delta t$
& CG & dCG & $r$  & \footnotesize dGMRES
& CG & dCG & $r$ & \footnotesize dGMRES
& CG & dCG & $r$ & \footnotesize dGMRES
& CG & dCG & $r$ & \footnotesize dGMRES \\
\hline
$10^{-2}$
& 3766 & 2528 & 0.8 & 1501
& 5255 & 3463 & 0.8 & 2100
& 7538 & 5003 & 1.0 & 3024
& 10631 & 6846 & 0.8 & 4011 \\

$10^{-3}$
& 3110 & 1057 & 1.6 & 779
& 4417 & 1430 & 1.5 & 1048
& 6231 & 1989 & 2.1 & 1446
& 8080 & 2709 & 1.2 & 1925 \\

$10^{-4}$
& \cellcolor{lightgray}2936
& \cellcolor{lightgray}465
& \cellcolor{lightgray}4.1 & \cellcolor{lightgray}392
& \cellcolor{lightgray}4110
& \cellcolor{lightgray}609
& \cellcolor{lightgray}3.3 & \cellcolor{lightgray}501
& 5807 & 836 & 4.8 & 667
& 8037 & 1091 & 2.9 & 870 \\

$10^{-5}$
& \cellcolor{lightgray}2940
& \cellcolor{lightgray}208
& \cellcolor{lightgray}7.8 & \cellcolor{lightgray}187
& \cellcolor{lightgray}4090
& \cellcolor{lightgray}277
& \cellcolor{lightgray}7.1 & \cellcolor{lightgray}247
& \cellcolor{lightgray}5741
& \cellcolor{lightgray}374
& \cellcolor{lightgray}7.8 & \cellcolor{lightgray}326
& \cellcolor{lightgray}7941
& \cellcolor{lightgray}489
& \cellcolor{lightgray}6.4 & \cellcolor{lightgray}420 \\

$10^{-6}$
& \cellcolor{lightgray}3185
& \cellcolor{lightgray}102
& \cellcolor{lightgray}17.1 & \cellcolor{lightgray}95
& \cellcolor{lightgray}4247
& \cellcolor{lightgray}133
& \cellcolor{lightgray}15.9 & \cellcolor{lightgray}125
& \cellcolor{lightgray}5845
& \cellcolor{lightgray}187
& \cellcolor{lightgray}16.6 & \cellcolor{lightgray}168
& \cellcolor{lightgray}8021
& \cellcolor{lightgray}243
& \cellcolor{lightgray}13.4 & \cellcolor{lightgray}218 \\

$10^{-7}$
& 6012 & 69 & 47.8 & 67
& 5845 & 75 & 36.8 & 72
& \cellcolor{lightgray}6745
& \cellcolor{lightgray}89
& \cellcolor{lightgray}28.9 & \cellcolor{lightgray}85
& \cellcolor{lightgray}8161
& \cellcolor{lightgray}113
& \cellcolor{lightgray}28.6 & \cellcolor{lightgray}108 \\

$10^{-8}$
& 14910 & 70 & 111.0 & 66
& 15581 & 75 & 99.7 & 72
& 16618 & 83 & 76.2 & 79
& 16315 & 84 & 73.9 & 81 \\
\hline
\end{tabular}
\end{table}

\subsection{\emph{Inexact deflation}: deflated Krylov methods for inexact operators}
\label{sec:inexact-numerics}

To assess the effect of the loss of the standard CG orthogonality
properties caused by the inexact inner solver, we first
report the results of the deflated CG method, \textcolor{black}{whose short recurrence preserves orthogonality only if the operator is applied exactly,}
%which relies on the shortrecurrence, 
and we then compare them with \mbox{FCG-KR}, \mbox{FCG-N($\infty$)} and FGMRES.
In all numerical tests, the inner system is solved by a
multigrid W-cycle with \PA{a RAS smoother}~\cite{Cancrini_deflated}, with four
levels and $m=5$ pre- and post-smoothing steps. 

\paragraph{\textbf{Iterations.}} Table~\ref{tab:DCGsolvers_h_innerp3} reports the number of outer iterations of
the deflated CG method (Out), the total number of multigrid
iterations required to solve the inner problem (Tot), and the
average number of multigrid inner iterations performed per outer
iteration (Inn). A dash (``{--}'') denotes failure to converge.
%within $n_{\max}=2500$ outer iterations. We call an entry ``critical'' (underlined) if the number of outer iterations is substantially higher than the one obtained, for the same $(h,\Delta t)$, with $c_F=0.01$. 
In the first block row of Table~\ref{tab:DCGsolvers_h_innerp3}, the inner tolerance is set following~(\ref{fixed_tol}), with $c_F=0.01$. 
%Larger values of $c_F$ correspond to a looser inner tolerance, and the number of critical cases increases accordingly. 
In the second to fourth block rows, the tolerance is \PA{adaptive;}
see~(\ref{tol}), with $c_A=0.02$, $0.01$ and $0.005$: larger values of $c_A$
yield cheaper inner solvers but more failures. When convergence is achieved, the
adaptive strategy systematically outperforms the fixed one, as shown by the total number of multigrid
iterations~(Tot).
\begin{table}[htbp]
\centering
\footnotesize
 \caption{Iteration counts for deflated CG for different values of $c_F$ in (\ref{fixed_tol}) and $c_A$ in (\ref{tol}). Grey-shaded entries indicate pairs \((h,\Delta t)\) for which spatial and temporal discretisation errors are comparable (see Remark~\ref{remark1}).}
\label{tab:DCGsolvers_h_innerp3}
\renewcommand{\arraystretch}{1.0}
\setlength{\tabcolsep}{4pt}

\begin{tabular}{c|c|ccc|ccc|ccc|ccc}
\hline
$c_F \ \text{or} \ c_A$ & $\Delta t$ 
& \multicolumn{3}{c|}{$h_1$} 
& \multicolumn{3}{c|}{$h_2$} 
& \multicolumn{3}{c|}{$h_3$} 
& \multicolumn{3}{c}{$h_4$}\\
\hline
& & Out & Tot & Inn 
& Out & Tot & Inn 
& Out & Tot & Inn 
& Out & Tot & Inn \\
\hline

\multirow{5}{*}{$c_F = 0.01$} &
$10^{-4}$ 
 & \cellcolor{lightgray} 467 & \cellcolor{lightgray}6779 & \cellcolor{lightgray} 15
 & \cellcolor{lightgray} 623 & \cellcolor{lightgray} 9426 & \cellcolor{lightgray} 15
 & 700 & 11100 & 16
 & 1102 & 20764 & 19 \\ &
$10^{-5}$ 
 & \cellcolor{lightgray} 212 & \cellcolor{lightgray} 3066 & \cellcolor{lightgray} 14 
 & \cellcolor{lightgray} 278 & \cellcolor{lightgray} 4232 & \cellcolor{lightgray} 15 
 & \cellcolor{lightgray} 376 & \cellcolor{lightgray} 5790 & \cellcolor{lightgray} 15 
 & \cellcolor{lightgray} 489 & \cellcolor{lightgray} 9115 & \cellcolor{lightgray} 19  \\ &
$10^{-6}$ 
 & \cellcolor{lightgray} 102 & \cellcolor{lightgray} 1512 & \cellcolor{lightgray} 15
 & \cellcolor{lightgray} 135 & \cellcolor{lightgray} 2039 & \cellcolor{lightgray} 15
 & \cellcolor{lightgray} 190 & \cellcolor{lightgray} 2899 & \cellcolor{lightgray} 15
 & \cellcolor{lightgray} 238 & \cellcolor{lightgray} 4435 & \cellcolor{lightgray} 19 \\ &
$10^{-7}$ 
 & 69 & 1006 & 15
 & 75 & 1143 & 15
 & \cellcolor{lightgray} 89 & \cellcolor{lightgray} 1363 & \cellcolor{lightgray} 15
 & \cellcolor{lightgray} 114 & \cellcolor{lightgray} 2017 & \cellcolor{lightgray} 18  \\ &
$10^{-8}$ 
 & 70 & 1023 & 15
 & 74 & 1118 & 15
 & 83 & 1282 & 15
 & 83 & 1524 & 18 \\
\hline

\multirow{5}{*}{$c_A = 0.02$} &
$10^{-4}$ 
 & \cellcolor{lightgray} 479 & \cellcolor{lightgray} 2174 & \cellcolor{lightgray} 5
 & \cellcolor{lightgray} 638 & \cellcolor{lightgray} 3132 & \cellcolor{lightgray} 5
 & 860 & 4196 & 5
 & 1127 & 6136 & 5  \\ &
$10^{-5}$ 
 & \cellcolor{lightgray} {--} & \cellcolor{lightgray} {--}  & \cellcolor{lightgray} {--} 
 & \cellcolor{lightgray} {--} & \cellcolor{lightgray} {--} & \cellcolor{lightgray} {--} 
 & \cellcolor{lightgray} {--} & \cellcolor{lightgray} {--} & \cellcolor{lightgray} {--} 
 & \cellcolor{lightgray} 503 & \cellcolor{lightgray} 2074 & \cellcolor{lightgray} 4 \\ &
$10^{-6}$ 
 & \cellcolor{lightgray} {--} & \cellcolor{lightgray} {--} & \cellcolor{lightgray} {--}
 & \cellcolor{lightgray} {--} & \cellcolor{lightgray} {--} & \cellcolor{lightgray} {--}
 & \cellcolor{lightgray} {--} & \cellcolor{lightgray} {--} & \cellcolor{lightgray} {--}
 & \cellcolor{lightgray} {--} & \cellcolor{lightgray} {--} & \cellcolor{lightgray} {--} \\ &
$10^{-7}$ 
 & 70 & 203
 & 3 & 103
 & 243 &  2 & \cellcolor{lightgray} {--}
 & \cellcolor{lightgray} {--}  & \cellcolor{lightgray} {--} &  \cellcolor{lightgray} {--} & \cellcolor{lightgray} {--} & \cellcolor{lightgray} {--} \\ &
$10^{-8}$ 
 & 70 & 213 & 3
 & 75 & 212 & 3
 & 83 & 216 & 3
 & 117 & 253 & 2 \\
\hline

\multirow{5}{*}{$c_A = 0.01$} &
$10^{-4}$ 
 & \cellcolor{lightgray} 476 & \cellcolor{lightgray} 2411 & \cellcolor{lightgray} 5
 & \cellcolor{lightgray} 634 & \cellcolor{lightgray} 3446 & \cellcolor{lightgray} 5
 & 854 & 4635 & 5
 & 1118 & 6819 & 6  \\ &
$10^{-5}$ 
 & \cellcolor{lightgray} 217 & \cellcolor{lightgray} 888  & \cellcolor{lightgray} 4 
 & \cellcolor{lightgray} 319 & \cellcolor{lightgray} 1264 & \cellcolor{lightgray} 4 
 & \cellcolor{lightgray} 384 & \cellcolor{lightgray} 1616 & \cellcolor{lightgray} 4 
 & \cellcolor{lightgray} 501 & \cellcolor{lightgray} 2315 & \cellcolor{lightgray} 5 \\ &
$10^{-6}$ 
 & \cellcolor{lightgray} 136 & \cellcolor{lightgray} 406 & \cellcolor{lightgray} 3
 & \cellcolor{lightgray} 245 & \cellcolor{lightgray} 575 & \cellcolor{lightgray} 2
 & \cellcolor{lightgray} {--} & \cellcolor{lightgray} {--} & \cellcolor{lightgray} {--}
 & \cellcolor{lightgray} 283 & \cellcolor{lightgray} 900 & \cellcolor{lightgray} 3 \\ &
$10^{-7}$ 
 & 69 & 227
 & 3 & 103
 & 266 &  3 & \cellcolor{lightgray} 162
 & \cellcolor{lightgray} 336  & \cellcolor{lightgray} 2 &  \cellcolor{lightgray} 174 & \cellcolor{lightgray} 397 & \cellcolor{lightgray} 2 \\ &
$10^{-8}$ 
 & 70 & 237 & 3
 & 74 & 232 & 3
 & 83 & 243 & 3
 & 85 & 244 & 3 \\
\hline

\multirow{5}{*}{$c_A = 0.005$} &
$10^{-4}$ 
 & \cellcolor{lightgray} 476 & \cellcolor{lightgray} 2635 & \cellcolor{lightgray} 6
 & \cellcolor{lightgray} 629 & \cellcolor{lightgray} 3742 & \cellcolor{lightgray} 6
 & 854 & 5162 & 6
 & 1114 & 7512 & 7  \\ &
$10^{-5}$ 
 & \cellcolor{lightgray} 215 & \cellcolor{lightgray} 971  & \cellcolor{lightgray} 5
 & \cellcolor{lightgray} 303 & \cellcolor{lightgray} 1360 & \cellcolor{lightgray} 4 
 & \cellcolor{lightgray} 382 & \cellcolor{lightgray} 1784 & \cellcolor{lightgray} 5 
 & \cellcolor{lightgray} 499 & \cellcolor{lightgray} 2555 & \cellcolor{lightgray} 5 \\ &
$10^{-6}$ 
 & \cellcolor{lightgray} 134 & \cellcolor{lightgray} 438 & \cellcolor{lightgray} 3
 & \cellcolor{lightgray} 171 & \cellcolor{lightgray} 548 & \cellcolor{lightgray} 3
 & \cellcolor{lightgray} 296 & \cellcolor{lightgray} 791 & \cellcolor{lightgray} 3
 & \cellcolor{lightgray} 276 & \cellcolor{lightgray} 988 & \cellcolor{lightgray} 4 \\ &
$10^{-7}$ 
 & 69 & 249
 & 4 & 78
 & 264 &  3 & \cellcolor{lightgray} 90
 & \cellcolor{lightgray} 296  & \cellcolor{lightgray} 3 &  \cellcolor{lightgray} 148 & \cellcolor{lightgray} 405 & \cellcolor{lightgray} 3 \\ &
$10^{-8}$ 
 & 70 & 261 & 4
 & 74 & 263 & 4
 & 83 & 268 & 3
 & 84 & 269 & 3 \\
\hline

\end{tabular}

\end{table}
When using an adaptive tolerance rule, certain choices of the user-defined parameter $c_A$ may cause the deflated CG method to fail to converge. 
%Both tolerance rules therefore cause critical cases or failures of the standard deflated CG. 
To assess whether it is due to the loss of conjugacy of the search directions under an inexact,
iteration-dependent operator, we replace the outer solver with \mbox{FCG-KR} and
repeat all the tests of Table~\ref{tab:DCGsolvers_h_innerp3}; the results
are reported in Table~\ref{tab:FCGKRsolvers_h_inner_c6p3}, with the same
conventions. As discussed in~\cite{Simoncini2007RecentCD}, for CG with inexact
matrix--vector products one faces a choice between a small inner tolerance,
keeping the three-term recurrence at the price of a loss of
orthogonality, and a larger tolerance, which requires the explicit
\PA{orthogonalisation} of the new vector and hence additional storage. 
We
investigate how this trade-off manifests itself in our problem by examining
Table~\ref{tab:DCGsolvers_h_innerp3} and
Table~\ref{tab:FCGKRsolvers_h_inner_c6p3}. For a small fixed tolerance,
the short recurrence appears to be sufficient. In contrast, when using the
adaptive tolerance rule, deflated CG fails in several
cases, whereas \mbox{FCG-KR} converges for all tested pairs $(h,\Delta t)$
and all considered values of $c_A$. These results suggest that the flexible variant is more robust \PA{to the choice of inner tolerance}, particularly when an adaptive stopping criterion is employed.
%We examine how well this picture applies to our problem by analyzing Table~\ref{tab:DCGsolvers_h_innerp3} and Table~\ref{tab:FCGKRsolvers_h_inner_c6p3}: for a small fixed tolerance the short recurrence is sufficient, and for a relaxed tolerance, which grows as the outer residual decreases, explicit orthogonalization is what allows convergence with very few inner iterations. In particular, a constant tolerance of the order of the outer one is not a relaxation in this sense, and the discussion in~\cite{Simoncini2007RecentCD} does not cover it: for $c_F\ge0.5$ the critical cases persist after orthogonalization, and therefore cannot be attributed to the loss of orthogonality alone. On the other hand, with the adaptive rule, \mbox{FCG-KR} converges for all the pairs $(h,\Delta t)$ and all the values of $c_A$, whereas the deflated CG fails in several cases.
\begin{table}[htbp]
\centering
\footnotesize
 \caption{Iteration counts for \mbox{FCG-KR} for different values of $c_F$ in (\ref{fixed_tol}) and $c_A$ in (\ref{tol}). Grey-shaded entries indicate pairs \((h,\Delta t)\) for which spatial and temporal discretisation errors are comparable (see Remark~\ref{remark1}).}
\label{tab:FCGKRsolvers_h_inner_c6p3}
\renewcommand{\arraystretch}{1.0}
\setlength{\tabcolsep}{4pt}

\begin{tabular}{c|c|ccc|ccc|ccc|ccc}
\hline
$c_F \ \text{or} \ c_A$ & $\Delta t$ 
& \multicolumn{3}{c|}{$h_1$} 
& \multicolumn{3}{c|}{$h_2$} 
& \multicolumn{3}{c|}{$h_3$} 
& \multicolumn{3}{c}{$h_4$}\\
\hline
& & Out & Tot & Inn 
& Out & Tot & Inn 
& Out & Tot & Inn 
& Out & Tot & Inn \\
\hline

\multirow{5}{*}{$c_F = 0.01$} &
$10^{-4}$ 
 & \cellcolor{lightgray} 423 & \cellcolor{lightgray}6149 & \cellcolor{lightgray} 15
 & \cellcolor{lightgray} 560 & \cellcolor{lightgray} 8468 & \cellcolor{lightgray} 15
 & 758 & 12115 & 16
 & 994 & 18678 & 19 \\ &
$10^{-5}$ 
 & \cellcolor{lightgray} 202 & \cellcolor{lightgray} 2921 & \cellcolor{lightgray} 14 
 & \cellcolor{lightgray} 263 & \cellcolor{lightgray} 4009 & \cellcolor{lightgray} 15 
 & \cellcolor{lightgray} 354 & \cellcolor{lightgray} 5451 & \cellcolor{lightgray} 15 
 & \cellcolor{lightgray} 462 & \cellcolor{lightgray} 8610 & \cellcolor{lightgray} 19  \\ &
$10^{-6}$ 
 & \cellcolor{lightgray} 101 & \cellcolor{lightgray} 1499 & \cellcolor{lightgray} 15
 & \cellcolor{lightgray} 132 & \cellcolor{lightgray} 1990 & \cellcolor{lightgray} 15
 & \cellcolor{lightgray} 185 & \cellcolor{lightgray} 2822 & \cellcolor{lightgray} 15
 & \cellcolor{lightgray} 230 & \cellcolor{lightgray} 4282 & \cellcolor{lightgray} 19 \\ &
$10^{-7}$ 
 & 69 & 1006 & 15
 & 75 & 1143 & 15
 & \cellcolor{lightgray} 89 & \cellcolor{lightgray} 1364 & \cellcolor{lightgray} 15
 & \cellcolor{lightgray} 113 & \cellcolor{lightgray} 1995 & \cellcolor{lightgray} 18  \\ &
$10^{-8}$ 
 & 70 & 1023 & 15
 & 74 & 1118 & 15
 & 83 & 1282 & 15
 & 83 & 1524 & 18 \\
\hline

\multirow{5}{*}{$c_A = 0.02$} &
$10^{-4}$ 
 & \cellcolor{lightgray} 425 & \cellcolor{lightgray} 2016 & \cellcolor{lightgray} 5
 & \cellcolor{lightgray} 564 & \cellcolor{lightgray} 2880 & \cellcolor{lightgray} 5
 & 764 & 3846 & 5
 & 1003 & 5629 & 6  \\ &
$10^{-5}$ 
 & \cellcolor{lightgray} 249 & \cellcolor{lightgray} 825  & \cellcolor{lightgray} 3 
 & \cellcolor{lightgray} 355 & \cellcolor{lightgray} 1141 & \cellcolor{lightgray} 3 
 & \cellcolor{lightgray} 500 & \cellcolor{lightgray} 1511 & \cellcolor{lightgray} 3 
 & \cellcolor{lightgray} 467 & \cellcolor{lightgray} 1980 & \cellcolor{lightgray} 4 \\ &
$10^{-6}$ 
 & \cellcolor{lightgray} 132 & \cellcolor{lightgray} 344 & \cellcolor{lightgray} 3
 & \cellcolor{lightgray} 314 & \cellcolor{lightgray} 596 & \cellcolor{lightgray} 2
 & \cellcolor{lightgray} 390 & \cellcolor{lightgray} 744 & \cellcolor{lightgray} 2
 & \cellcolor{lightgray} 428 & \cellcolor{lightgray} 930 & \cellcolor{lightgray} 2 \\ &
$10^{-7}$ 
 & 70 & 203
 & 3 & 102
 & 242 &  2 & \cellcolor{lightgray} 281
 & \cellcolor{lightgray} 427  & \cellcolor{lightgray} 2 &  \cellcolor{lightgray} 276 & \cellcolor{lightgray} 459 & \cellcolor{lightgray} 2 \\ &
$10^{-8}$ 
 & 70 & 213 & 3
 & 75 & 212 & 3
 & 83 & 216 & 3
 & 116 & 252 & 2 \\
\hline

\multirow{5}{*}{$c_A = 0.01$} &
$10^{-4}$ 
 & \cellcolor{lightgray} 423 & \cellcolor{lightgray} 2238 & \cellcolor{lightgray} 5
 & \cellcolor{lightgray} 561 & \cellcolor{lightgray} 3159 & \cellcolor{lightgray} 6
 & 761 & 4270 & 6
 & 996 & 6247 & 6  \\ &
$10^{-5}$ 
 & \cellcolor{lightgray} 206 & \cellcolor{lightgray} 854  & \cellcolor{lightgray} 4 
 & \cellcolor{lightgray} 294 & \cellcolor{lightgray} 1207 & \cellcolor{lightgray} 4 
 & \cellcolor{lightgray} 357 & \cellcolor{lightgray} 1543 & \cellcolor{lightgray} 4 
 & \cellcolor{lightgray} 463 & \cellcolor{lightgray} 2205 & \cellcolor{lightgray} 5 \\ &
$10^{-6}$ 
 & \cellcolor{lightgray} 132 & \cellcolor{lightgray} 400 & \cellcolor{lightgray} 3
 & \cellcolor{lightgray} 233 & \cellcolor{lightgray} 560 & \cellcolor{lightgray} 2
 & \cellcolor{lightgray} 404 & \cellcolor{lightgray} 823 & \cellcolor{lightgray} 2
 & \cellcolor{lightgray} 268 & \cellcolor{lightgray} 875 & \cellcolor{lightgray} 3 \\ &
$10^{-7}$ 
 & 69 & 227
 & 3 & 102
 & 265 &  3 & \cellcolor{lightgray} 159
 & \cellcolor{lightgray} 333  & \cellcolor{lightgray} 2 &  \cellcolor{lightgray} 170 & \cellcolor{lightgray} 393 & \cellcolor{lightgray} 2 \\ &
$10^{-8}$ 
 & 70 & 237 & 3
 & 74 & 232 & 3
 & 83 & 243 & 3
 & 84 & 243 & 3 \\
\hline

\multirow{5}{*}{$c_A = 0.005$} &
$10^{-4}$ 
 & \cellcolor{lightgray} 423 & \cellcolor{lightgray} 2443 & \cellcolor{lightgray} 6
 & \cellcolor{lightgray} 561  & \cellcolor{lightgray} 3440 & \cellcolor{lightgray} 6
 & 759 & 4734 & 6
 & 994 & 6881 & 7  \\ &
$10^{-5}$ 
 & \cellcolor{lightgray} 203 & \cellcolor{lightgray} 941  & \cellcolor{lightgray} 5
 & \cellcolor{lightgray} 280 & \cellcolor{lightgray} 1308 & \cellcolor{lightgray} 5 
 & \cellcolor{lightgray} 355 & \cellcolor{lightgray} 1707 & \cellcolor{lightgray} 5 
 & \cellcolor{lightgray} 462 & \cellcolor{lightgray} 2429 & \cellcolor{lightgray} 5 \\ & 
$10^{-6}$ 
 & \cellcolor{lightgray} 130 & \cellcolor{lightgray} 435 & \cellcolor{lightgray} 3
 & \cellcolor{lightgray} 164 & \cellcolor{lightgray} 538 & \cellcolor{lightgray} 3
 & \cellcolor{lightgray} 280 & \cellcolor{lightgray} 769 & \cellcolor{lightgray} 3
 & \cellcolor{lightgray} 261 & \cellcolor{lightgray} 964 & \cellcolor{lightgray} 4 \\ &
$10^{-7}$ 
 & 69 & 249
 & 4 & 77
 & 263 &  3 & \cellcolor{lightgray} 89
 & \cellcolor{lightgray} 295  & \cellcolor{lightgray} 3 &  \cellcolor{lightgray} 144 & \cellcolor{lightgray} 401 & \cellcolor{lightgray} 3 \\ &
$10^{-8}$ 
 & 70 & 261 & 4
 & 74 & 263 & 4
 & 83 & 268 & 3
 & 84 & 269 & 3 \\
\hline
\end{tabular}

\end{table}
We then report the results for \mbox{FCG-N($\infty$)} and FGMRES in Tables~\ref{tab:FCGsolvers_h_inner_c6p3} and~\ref{tab:FGMRESsolvers_h_inner_c6p3}, respectively. Like \mbox{FCG-KR},
both methods converge for all the tested pairs $(h,\Delta t)$ and all the values
of $c_A$. As for deflated~CG, the adaptive rule substantially reduces
the total number of multigrid iterations with respect to the fixed tolerance,
since only a few inner iterations per outer iteration are needed. \mbox{FCG-KR} is the
most sensitive to $c_A$, requiring in some cases noticeably more outer
iterations than \mbox{FCG-N($\infty$)} and FGMRES, while FGMRES attains the smallest,
or a comparable, total number of inner iterations, consistently with the fact
that it \PA{minimises} the Euclidean norm of the residual, which is also the stopping
criterion. %Where deflated~CG converges, its iteration counts are close to those of the flexible methods, so the loss of conjugacy affects its reliability rather than its efficiency in terms of iterations.
\begin{table}[htbp]
\centering
\footnotesize
\caption{Iteration counts for \mbox{FCG-N($\infty$)} for different values of $c_F$ in (\ref{fixed_tol}) and $c_A$ in (\ref{tol}). Grey-shaded entries indicate pairs \((h,\Delta t)\) for which spatial and temporal discretisation errors are comparable (see Remark~\ref{remark1}).}
\label{tab:FCGsolvers_h_inner_c6p3}
\renewcommand{\arraystretch}{1.0}
\setlength{\tabcolsep}{4pt}
\begin{tabular}{c|c|ccc|ccc|ccc|ccc}
\hline
$c_F \ \text{or} \ c_A$ & $\Delta t$ 
& \multicolumn{3}{c|}{$h_1$} 
& \multicolumn{3}{c|}{$h_2$} 
& \multicolumn{3}{c|}{$h_3$} 
& \multicolumn{3}{c}{$h_4$}\\
\hline
& & Out & Tot & Inn 
& Out & Tot & Inn 
& Out & Tot & Inn 
& Out & Tot & Inn \\
\hline
\multirow{5}{*}{$c_F = 0.01$} &
$10^{-4}$ 
 & \cellcolor{lightgray} 423 & \cellcolor{lightgray} 6261 & \cellcolor{lightgray} 15
 & \cellcolor{lightgray} 560 & \cellcolor{lightgray} 8568 & \cellcolor{lightgray} 15
 & 758 & 11733 & 15 & 994 & 18052 & 18 \\ &
$10^{-5}$ 
 & \cellcolor{lightgray} 202 & \cellcolor{lightgray} 2980 & \cellcolor{lightgray} 15 
 & \cellcolor{lightgray} 263 & \cellcolor{lightgray} 4038 & \cellcolor{lightgray} 15 
 & \cellcolor{lightgray} 354 & \cellcolor{lightgray} 5486 & \cellcolor{lightgray} 15 
 & \cellcolor{lightgray} 462 & \cellcolor{lightgray} 8452 & \cellcolor{lightgray} 18 \\ &
$10^{-6}$ 
 & \cellcolor{lightgray} 101 & \cellcolor{lightgray} 1488 & \cellcolor{lightgray} 15
 & \cellcolor{lightgray} 132 & \cellcolor{lightgray} 2029 & \cellcolor{lightgray} 15
 & \cellcolor{lightgray} 185 & \cellcolor{lightgray} 2894 & \cellcolor{lightgray} 16
 & \cellcolor{lightgray} 230 & \cellcolor{lightgray} 4220 & \cellcolor{lightgray} 18 \\ &
$10^{-7}$ 
 & 69 & 1002 & 15
 & 75 & 1166 & 16
 & \cellcolor{lightgray} 89 & \cellcolor{lightgray} 1398 & \cellcolor{lightgray} 16
 & \cellcolor{lightgray} 113 & \cellcolor{lightgray} 2039 & \cellcolor{lightgray} 18 \\ &
$10^{-8}$ 
 & 70 & 1029 & 15
 & 74 & 1141 & 15
 & 83 & 1321 & 16
 & 83 & 1596 & 19 \\
\hline
\multirow{5}{*}{$c_A = 0.02$} &
$10^{-4}$ 
 & \cellcolor{lightgray} 423 & \cellcolor{lightgray} 2126 & \cellcolor{lightgray} 5
 & \cellcolor{lightgray} 561 & \cellcolor{lightgray} 2869 & \cellcolor{lightgray} 5
 & 758 & 3835 & 5 & 994 & 5709 & 6 \\ &
$10^{-5}$ 
 & \cellcolor{lightgray} 203 & \cellcolor{lightgray} 819 & \cellcolor{lightgray} 4 
 & \cellcolor{lightgray} 279 & \cellcolor{lightgray} 1072 & \cellcolor{lightgray} 4 
 & \cellcolor{lightgray} 355 & \cellcolor{lightgray} 1388 & \cellcolor{lightgray} 4 
 & \cellcolor{lightgray} 462 & \cellcolor{lightgray} 2015 & \cellcolor{lightgray} 4 \\ &
$10^{-6}$ 
 & \cellcolor{lightgray} 130 & \cellcolor{lightgray} 373 & \cellcolor{lightgray} 3
 & \cellcolor{lightgray} 163 & \cellcolor{lightgray} 456 & \cellcolor{lightgray} 3
 & \cellcolor{lightgray} 196 & \cellcolor{lightgray} 589 & \cellcolor{lightgray} 3
 & \cellcolor{lightgray} 257 & \cellcolor{lightgray} 801 & \cellcolor{lightgray} 3 \\ &
$10^{-7}$ 
 & 69 & 207 & 3
 & 77 & 221 & 3 & \cellcolor{lightgray} 90 
 & \cellcolor{lightgray} 258 & \cellcolor{lightgray} 3 & \cellcolor{lightgray} 150 
 & \cellcolor{lightgray} 356 & \cellcolor{lightgray} 2 \\ &
$10^{-8}$ 
 & 70 & 215 & 3
 & 74 & 225 & 3
 & 83 & 233 & 3
 & 84 & 234 & 3 \\
\hline
\multirow{5}{*}{$c_A = 0.01$} &
$10^{-4}$ 
 & \cellcolor{lightgray} 423 & \cellcolor{lightgray} 2315 & \cellcolor{lightgray} 5
 & \cellcolor{lightgray} 561 & \cellcolor{lightgray} 3158 & \cellcolor{lightgray} 6
 & 758 & 4245 & 6 & 994 & 6322 & 6 \\ &
$10^{-5}$ 
 & \cellcolor{lightgray} 203 & \cellcolor{lightgray} 897 & \cellcolor{lightgray} 4 
 & \cellcolor{lightgray} 266 & \cellcolor{lightgray} 1174 & \cellcolor{lightgray} 4 
 & \cellcolor{lightgray} 355 & \cellcolor{lightgray} 1542 & \cellcolor{lightgray} 4 
 & \cellcolor{lightgray} 462 & \cellcolor{lightgray} 2253 & \cellcolor{lightgray} 5 \\ &
$10^{-6}$ 
 & \cellcolor{lightgray} 128 & \cellcolor{lightgray} 407 & \cellcolor{lightgray} 3
 & \cellcolor{lightgray} 161 & \cellcolor{lightgray} 499 & \cellcolor{lightgray} 3
 & \cellcolor{lightgray} 188 & \cellcolor{lightgray} 647 & \cellcolor{lightgray} 3
 & \cellcolor{lightgray} 236 & \cellcolor{lightgray} 861 & \cellcolor{lightgray} 4 \\ &
$10^{-7}$ 
 & 69 & 231 & 3
 & 75 & 248 & 3 & \cellcolor{lightgray} 89 
 & \cellcolor{lightgray} 278 & \cellcolor{lightgray} 3 & \cellcolor{lightgray} 140 
 & \cellcolor{lightgray} 380 & \cellcolor{lightgray} 3 \\ &
$10^{-8}$ 
 & 70 & 236 & 3
 & 74 & 248 & 3
 & 83 & 262 & 3
 & 83 & 262 & 3 \\
\hline
\multirow{5}{*}{$c_A = 0.005$} &
$10^{-4}$ 
 & \cellcolor{lightgray} 423 & \cellcolor{lightgray} 2534 & \cellcolor{lightgray} 6
 & \cellcolor{lightgray} 561 & \cellcolor{lightgray} 3471 & \cellcolor{lightgray} 6
 & 758 & 4655 & 6 & 994 & 6978 & 7 \\ &
$10^{-5}$ 
 & \cellcolor{lightgray} 203 & \cellcolor{lightgray} 985 & \cellcolor{lightgray} 5 
 & \cellcolor{lightgray} 264 & \cellcolor{lightgray} 1286 & \cellcolor{lightgray} 5 
 & \cellcolor{lightgray} 354 & \cellcolor{lightgray} 1709 & \cellcolor{lightgray} 5 
 & \cellcolor{lightgray} 462 & \cellcolor{lightgray} 2498 & \cellcolor{lightgray} 5 \\ &
$10^{-6}$ 
 & \cellcolor{lightgray} 102 & \cellcolor{lightgray} 422 & \cellcolor{lightgray} 4
 & \cellcolor{lightgray} 133 & \cellcolor{lightgray} 526 & \cellcolor{lightgray} 4
 & \cellcolor{lightgray} 186 & \cellcolor{lightgray} 716 & \cellcolor{lightgray} 4
 & \cellcolor{lightgray} 230 & \cellcolor{lightgray} 952 & \cellcolor{lightgray} 4 \\ &
$10^{-7}$ 
 & 69 & 257 & 4
 & 75 & 276 & 4 & \cellcolor{lightgray} 89 
 & \cellcolor{lightgray} 315 & \cellcolor{lightgray} 4 & \cellcolor{lightgray} 114 
 & \cellcolor{lightgray} 390 & \cellcolor{lightgray} 3 \\ &
$10^{-8}$ 
 & 70 & 265 & 4
 & 74 & 276 & 4
 & 83 & 288 & 3
 & 83 & 291 & 4 \\
\hline
\end{tabular}
\end{table}
\begin{table}[htbp]
\centering
\footnotesize
\caption{Iteration counts for FGMRES for different values of $c_F$ in (\ref{fixed_tol}) and $c_A$ in (\ref{tol}). Grey-shaded entries indicate pairs \((h,\Delta t)\) for which spatial and temporal discretisation errors are comparable (see Remark~\ref{remark1}).}
\label{tab:FGMRESsolvers_h_inner_c6p3}
\renewcommand{\arraystretch}{1.0}
\setlength{\tabcolsep}{4pt}
\begin{tabular}{c|c|ccc|ccc|ccc|ccc}
\hline
$c_F \ \text{or} \ c_A$ & $\Delta t$ 
& \multicolumn{3}{c|}{$h_1$} 
& \multicolumn{3}{c|}{$h_2$} 
& \multicolumn{3}{c|}{$h_3$} 
& \multicolumn{3}{c}{$h_4$}\\
\hline
& & Out & Tot & Inn 
& Out & Tot & Inn 
& Out & Tot & Inn 
& Out & Tot & Inn \\
\hline
\multirow{5}{*}{$c_F = 0.01$} &
$10^{-4}$ 
 & \cellcolor{lightgray} 390 & \cellcolor{lightgray} 5771 & \cellcolor{lightgray} 15
 & \cellcolor{lightgray} 504 & \cellcolor{lightgray} 7706 & \cellcolor{lightgray} 15
 & 665 & 10300 & 15 & 871 & 15759 & 18 \\ &
$10^{-5}$ 
 & \cellcolor{lightgray} 189 & \cellcolor{lightgray} 2788 & \cellcolor{lightgray} 15 
 & \cellcolor{lightgray} 244 & \cellcolor{lightgray} 3743 & \cellcolor{lightgray} 15 
 & \cellcolor{lightgray} 327 & \cellcolor{lightgray} 5062 & \cellcolor{lightgray} 15 
 & \cellcolor{lightgray} 415 & \cellcolor{lightgray} 7585 & \cellcolor{lightgray} 18 \\ &
$10^{-6}$ 
 & \cellcolor{lightgray} 97 & \cellcolor{lightgray} 1429 & \cellcolor{lightgray} 15
 & \cellcolor{lightgray} 126 & \cellcolor{lightgray} 1937 & \cellcolor{lightgray} 15
 & \cellcolor{lightgray} 173 & \cellcolor{lightgray} 2706 & \cellcolor{lightgray} 16
 & \cellcolor{lightgray} 214 & \cellcolor{lightgray} 3922 & \cellcolor{lightgray} 18 \\ &
$10^{-7}$ 
 & 67 & 972 & 14
 & 72 & 1120 & 16
 & \cellcolor{lightgray} 86 & \cellcolor{lightgray} 1352 & \cellcolor{lightgray} 16
 & \cellcolor{lightgray} 108 & \cellcolor{lightgray} 1951 & \cellcolor{lightgray} 18 \\ &
$10^{-8}$ 
 & 68 & 1001 & 15
 & 72 & 1111 & 15
 & 80 & 1274 & 16
 & 80 & 1539 & 19 \\
\hline
\multirow{5}{*}{$c_A = 0.02$} &
$10^{-4}$ 
 & \cellcolor{lightgray} 392 & \cellcolor{lightgray} 1733 & \cellcolor{lightgray} 4
 & \cellcolor{lightgray} 506 & \cellcolor{lightgray} 2283 & \cellcolor{lightgray} 5
 & 670 & 2959 & 4 & 879 & 4273 & 5 \\ &
$10^{-5}$ 
 & \cellcolor{lightgray} 219 & \cellcolor{lightgray} 738 & \cellcolor{lightgray} 3 
 & \cellcolor{lightgray} 275 & \cellcolor{lightgray} 924 & \cellcolor{lightgray} 3 
 & \cellcolor{lightgray} 339 & \cellcolor{lightgray} 1161 & \cellcolor{lightgray} 3 
 & \cellcolor{lightgray} 426 & \cellcolor{lightgray} 1634 & \cellcolor{lightgray} 4 \\ &
$10^{-6}$ 
 & \cellcolor{lightgray} 126 & \cellcolor{lightgray} 341 & \cellcolor{lightgray} 3
 & \cellcolor{lightgray} 182 & \cellcolor{lightgray} 437 & \cellcolor{lightgray} 2
 & \cellcolor{lightgray} 281 & \cellcolor{lightgray} 608 & \cellcolor{lightgray} 2
 & \cellcolor{lightgray} 358 & \cellcolor{lightgray} 803 & \cellcolor{lightgray} 2 \\ &
$10^{-7}$ 
 & 67 & 194 & 3
 & 77 & 210 & 3 & \cellcolor{lightgray} 113 
 & \cellcolor{lightgray} 254 & \cellcolor{lightgray} 2 & \cellcolor{lightgray} 194 
 & \cellcolor{lightgray} 372 & \cellcolor{lightgray} 2 \\ &
$10^{-8}$ 
 & 68 & 201 & 3
 & 72 & 206 & 3
 & 80 & 213 & 3
 & 81 & 219 & 3 \\
\hline
\multirow{5}{*}{$c_A = 0.01$} &
$10^{-4}$ 
 & \cellcolor{lightgray} 391 & \cellcolor{lightgray} 1923 & \cellcolor{lightgray} 5
 & \cellcolor{lightgray} 504 & \cellcolor{lightgray} 2535 & \cellcolor{lightgray} 5
 & 667 & 3305 & 5 & 873 & 4765 & 5 \\ &
$10^{-5}$ 
 & \cellcolor{lightgray} 191 & \cellcolor{lightgray} 788 & \cellcolor{lightgray} 4 
 & \cellcolor{lightgray} 255 & \cellcolor{lightgray} 1010 & \cellcolor{lightgray} 4 
 & \cellcolor{lightgray} 330 & \cellcolor{lightgray} 1281 & \cellcolor{lightgray} 4 
 & \cellcolor{lightgray} 418 & \cellcolor{lightgray} 1817 & \cellcolor{lightgray} 4 \\ &
$10^{-6}$ 
 & \cellcolor{lightgray} 124 & \cellcolor{lightgray} 371 & \cellcolor{lightgray} 3
 & \cellcolor{lightgray} 138 & \cellcolor{lightgray} 435 & \cellcolor{lightgray} 3
 & \cellcolor{lightgray} 197 & \cellcolor{lightgray} 578 & \cellcolor{lightgray} 3
 & \cellcolor{lightgray} 258 & \cellcolor{lightgray} 777 & \cellcolor{lightgray} 3 \\ &
$10^{-7}$ 
 & 67 & 215 & 3
 & 73 & 229 & 3 & \cellcolor{lightgray} 86 
 & \cellcolor{lightgray} 259 & \cellcolor{lightgray} 3 & \cellcolor{lightgray} 124 
 & \cellcolor{lightgray} 336 & \cellcolor{lightgray} 3 \\ &
$10^{-8}$ 
 & 68 & 221 & 3
 & 72 & 233 & 3
 & 80 & 240 & 3
 & 80 & 336 & 4 \\
\hline
\multirow{5}{*}{$c_A = 0.005$} &
$10^{-4}$ 
 & \cellcolor{lightgray} 390 & \cellcolor{lightgray} 2117 & \cellcolor{lightgray} 5
 & \cellcolor{lightgray} 504 & \cellcolor{lightgray} 2808 & \cellcolor{lightgray} 6
 & 666 & 3651 & 5 & 871 & 5318 & 6 \\ &
$10^{-5}$ 
 & \cellcolor{lightgray} 192 & \cellcolor{lightgray} 865 & \cellcolor{lightgray} 5 
 & \cellcolor{lightgray} 247 & \cellcolor{lightgray} 1098 & \cellcolor{lightgray} 4 
 & \cellcolor{lightgray} 328 & \cellcolor{lightgray} 1408 & \cellcolor{lightgray} 4 
 & \cellcolor{lightgray} 415 & \cellcolor{lightgray} 2016 & \cellcolor{lightgray} 5 \\ &
$10^{-6}$ 
 & \cellcolor{lightgray} 102 & \cellcolor{lightgray} 388 & \cellcolor{lightgray} 4
 & \cellcolor{lightgray} 129 & \cellcolor{lightgray} 471 & \cellcolor{lightgray} 4
 & \cellcolor{lightgray} 176 & \cellcolor{lightgray} 626 & \cellcolor{lightgray} 4
 & \cellcolor{lightgray} 217 & \cellcolor{lightgray} 820 & \cellcolor{lightgray} 4 \\ &
$10^{-7}$ 
 & 67 & 242 & 4
 & 72 & 254 & 4 & \cellcolor{lightgray} 86 
 & \cellcolor{lightgray} 287 & \cellcolor{lightgray} 3 & \cellcolor{lightgray} 109 
 & \cellcolor{lightgray} 358 & \cellcolor{lightgray} 3 \\ &
$10^{-8}$ 
 & 68 & 246 & 4
 & 72 & 254 & 4
 & 80 & 267 & 3
 & 80 & 268 & 3 \\
\hline
\end{tabular}
\end{table}
\begin{table}[htbp]
\centering
\footnotesize
\caption{Ratio of computational times with respect to \mbox{FCG-N($\infty$)} for the pairs $(h,\Delta t)$
for which spatial and temporal discretisation errors are comparable (see Remark~\ref{remark1}), with $r_{1}=T_{\mathrm{dCG}}/T_{\mathrm{FCG\text{-}N}}$, $r_{2}=T_{\mathrm{FCG\text{-}KR}}/T_{\mathrm{FCG\text{-}N}}$, $r_{3}=T_{\mathrm{FGMRES}}/T_{\mathrm{FCG\text{-}N}}$.}
\label{tab:time_ratios}
\renewcommand{\arraystretch}{1.0}
\setlength{\tabcolsep}{1.2pt}

% ---------------- sinistra: h1, h2 ----------------
\begin{minipage}[t]{0.4\textwidth}
\centering
\resizebox{\textwidth}{!}{%
\footnotesize \begin{tabular}{c|c|ccc|ccc}
\hline
$c_A$ & $\Delta t$ & \multicolumn{3}{c|}{$h_1$} & \multicolumn{3}{c}{$h_2$} \\
\hline
 & & $r_1$ & $r_2$ & $r_3$ & $r_1$ & $r_2$ & $r_3$ \\
\hline
\multirow{3}{*}{$c_A = 0.02$}
 & $10^{-4}$ & 1.02 & 0.97 & 0.80 & 1.09 & 1.01 & 0.80 \\
 & $10^{-5}$ & -- & 0.98 & 0.89 & -- & 1.08 & 0.86 \\
 & $10^{-6}$ & -- & 1.02 & 0.91 & -- & 1.36 & 0.97 \\
\hline
\multirow{3}{*}{$c_A = 0.01$}
 & $10^{-4}$ & 1.05 & 0.96 & 0.83 & 1.06 & 0.98 & 0.78  \\
 & $10^{-5}$ & 1.00 & 0.97 & 0.88 & 1.13 & 1.03 & 0.85 \\
 & $10^{-6}$ & 1.03 & 1.02 & 0.91 & 1.18 & 1.15 & 0.87 \\
\hline
\end{tabular}}
\end{minipage}
\hspace{0.5cm}
%\hfill
% ---------------- destra: h3, h4 ----------------
\begin{minipage}[t]{0.4\textwidth}
\centering
\resizebox{\textwidth}{!}{%
\begin{tabular}{c|c|ccc|ccc}
\hline
$c_A$ & $\Delta t$ & \multicolumn{3}{c|}{$h_3$} & \multicolumn{3}{c}{$h_4$} \\
\hline
 & & $r_1$ & $r_2$ & $r_3$ & $r_1$ & $r_2$ & $r_3$ \\
\hline
\multirow{3}{*}{$c_A = 0.02$}
 & $10^{-5}$ & -- & 1.15 & 0.86 & 1.07 & 1.00 & 0.82 \\
 & $10^{-6}$ & -- & 1.25 & 1.03 & -- & 1.20 & 1.01 \\
 & $10^{-7}$ & -- & 1.65 & 0.97 & -- & 1.20 & 0.93 \\
\hline
\multirow{3}{*}{$c_A = 0.01$}
 & $10^{-5}$ & 1.05 & 1.00 & 0.83 & 1.02 & 1.02 & 0.80 \\
 & $10^{-6}$ & -- & 1.30 & 0.89 & 1.02 & 1.01 & 0.88 \\
 & $10^{-7}$ & 1.27 & 1.25 & 0.96 & 1.09 & 1.09 & 0.89 \\
\hline
\end{tabular}}
\end{minipage}

\end{table}
\paragraph{\textbf{Computational times.}}Table~\ref{tab:time_ratios} reports the computational times of deflated CG,
\mbox{FCG-KR} and FGMRES relative to \mbox{FCG-N($\infty$)}, for $c_A=0.02$ and $0.01$, and
for the pairs $(h,\Delta t)$ with comparable spatial and temporal errors. Times
refer to a single time step and to the outer solver only. FGMRES is in general the fastest
method, in line with the reduction of the total number of inner iterations,
although its advantage over \mbox{FCG-N($\infty$)} decreases as $\Delta t$ decreases.
\mbox{FCG-KR} is comparable to \mbox{FCG-N($\infty$)} in most cases, but becomes noticeably
slower when it requires a larger total number of inner iterations. Finally, where deflated CG converges, it
is never faster than \mbox{FCG-N($\infty$)}, \textcolor{black}{since its
short recurrence is affected by the inexact inner solver and requires more outer iterations
at essentially the same cost per iteration.}
%, which suggests that the cost is dominated by the inner multigrid solves rather than by the orthogonalisation.
\paragraph{\textbf{Memory storage.}} Concerning memory, deflated CG relies on a short recurrence and requires only
$O(n)$ storage, even if the
inner problem is solved inexactly. In contrast, \mbox{FCG-KR}, \mbox{FCG-N($\infty$)} and
FGMRES store all previous search directions (for FGMRES, the bases $Q$ and
$Z$), i.e.\ about $2kn$ entries: the robustness of the flexible methods is
paid for with a storage growing linearly with $k$.

\section{Conclusions} \label{sec:conclusions}
We studied deflation-based solvers for the pseudo-stress formulation of the
unsteady Stokes equations, considering both exact and inexact \PA{solutions} of
the inner system, which reduces to a Laplacian problem, and different choices of the outer iterative solver. 
\textcolor{black}{The study was motivated by the question raised by L.F.
on whether GMRES is a valid alternative to flexible CG in this setting. Our
answer is affirmative, and the main findings are the following.
\begin{itemize}
  \item \emph{Exact deflation.} The deflated operator is fixed and SPD, and both CG and GMRES converge. GMRES requires fewer
        iterations, as it minimises the Euclidean norm of the residual, which is
        also the stopping criterion. CG is cheaper per iteration and requires
        constant storage, independent of the number of iterations.
  \item \emph{Inexact deflation.} When the inner system is solved by multigrid,
        the short recurrence of deflated CG may break down, especially with
        an adaptive inner tolerance. The flexible methods \mbox{FCG-KR},
        \mbox{FCG-N($\infty$)} and FGMRES converge in all the tested cases.
  \item \emph{FGMRES versus flexible CG.} FGMRES is the most efficient method in
        terms of both iterations and computational time, at the price of
        storage growing linearly with the number of outer iterations. It is
        therefore a valid alternative to flexible CG.
  \item \emph{Inner tolerance.} The adaptive tolerance rule drastically reduces
        the cost of the inner solver with respect to a fixed tolerance. Adaptive
        \emph{inexact deflation} combined with flexible Krylov methods is thus a
        robust and efficient strategy.
\end{itemize}}
%When the inner system is solved exactly, the deflated operator is fixed and symmetric positive definite: CG and GMRES both converge, GMRES in fewer iterations, as it \PA{minimises} the Euclidean norm of the residual used as a stopping criterion, whereas CG is cheaper per iteration and requires \PA{constant} storage, independent of the number of iterations. When the inner system is solved inexactly by multigrid, the short recurrence of deflated CG may break down, in particular with an adaptive inner tolerance, whereas the flexible methods FCG~-KR, \mbox{FCG-N($\infty$)} and FGMRES converge in all the tested cases. Among them, FGMRES is the most efficient in terms of iterations and computational time, at the price of \PA{storage} growing linearly with the number of outer iterations. The adaptive tolerance rule drastically reduces the cost of the inner solver with respect to a fixed tolerance, making the combination of adaptive \PA{\emph{inexact deflation}} and flexible Krylov methods a robust and efficient strategy.

%\section*{Acknowledgments}
%This work is funded by the European Union (ERC SyG, NEMESIS, project number 101115663). Views and opinions expressed are however those of the authors only and do not necessarily reflect those of the European Union or the European Research Council Executive Agency. All authors are members of the Indam GNCS group.

%\bibliographystyle{siamplain}
\bibliographystyle{amsplain}
\bibliography{references}

\end{document}